\documentclass{article}
\usepackage[english]{}
\usepackage[utf8]{inputenc}

\usepackage{ulem}
\usepackage{amsmath}
\usepackage{amssymb}
\usepackage{graphicx}
\usepackage{color}
\usepackage{amsfonts}
\usepackage{setspace}
\usepackage[absolute,overlay]{textpos}
\usepackage{tikz}
\usepackage{multirow}
\usepackage{caption}
\usepackage{subcaption}
\usepackage{authblk}
\usepackage[right]{lineno}
\usepackage{hyperref}
\usepackage{comment}
\usepackage{placeins}
\newcommand{\new}[1]{{\color{black}#1}}
\renewcommand{\div}{\mathop{\rm div}\nolimits}

\title{Dynamic Multicontinuum Homogenization for \new{Two-Phase} Reactive Flow \new{in Porous Media}}

\date{}

\author[a]{Mohammed Al Kobaisi \thanks{Corresponding author}}
\author[a]{Dmitry Ammosov}
\author[b]{Yalchin Efendiev}

\affil[a]{Chemical and Petroleum Engineering Department, Khalifa University of Science and Technology, Abu Dhabi, 127788, UAE}
\affil[b]{Department of Mathematics, Texas A\&M University, College Station, TX 77843, USA}

\begin{document}

\maketitle

\begin{abstract}
\new{
In this paper, we derive a multicontinuum macroscopic model for two-phase reactive flow in porous media. We consider a pore-scale model described by the Stokes equations coupled with a convection equation for the phase variable and a convection-diffusion-reaction equation for the chemical species. In such problems, the distribution of fluid phases evolves in time and affects the transport and reaction processes. The main idea of our approach is to use the fine-scale phase variable to define continua associated with different fluid phases. This leads to a dynamic multicontinuum representation of the underlying problem. To derive the macroscopic equations, we apply the recently developed Multicontinuum Generalized Multiscale Finite Element Method (MC-GMsFEM). For this purpose, we construct multiscale basis functions and represent them in terms of average and gradient components. To account for the Henry condition at the interface between the fluid phases, we introduce an auxiliary concentration variable that is continuous across the interface. We formulate the corresponding constrained problems such that the macroscopic concentration variables represent the average concentrations in different fluid phases. Then, we obtain multicontinuum expansions of the fine-scale fields and derive the corresponding macroscopic equations for flow, saturation, and concentration. We present numerical results for a model problem of two-phase reactive flow. The results demonstrate that the proposed multicontinuum model can accurately approximate the corresponding coarse-scale quantities.
}
\end{abstract}

\new{
}

\section{Introduction}

% motivation: two-phase reactive flows in porous media

Reactive flow processes \new{in porous media} arise in many subsurface and geochemical applications, including $\mathrm{CO}_2$ sequestration, enhanced oil recovery, and mineral dissolution \new{and} precipitation (\cite{steefel2005reactive}). Mathematical modeling of these processes is challenging due to the \new{coupling of} fluid flow, transport of chemical species, and \new{chemical reactions}. In this paper, we focus on \new{two-phase reactive flow in porous media. In such problems, the spatial distribution of fluid phases affects the transport of chemical species and determines the regions where chemical reactions can occur. Moreover, the distribution of fluid phases and reactive regions can evolve in time. These fine-scale features can strongly influence the effective macroscopic behavior of the system.}

% pore-scale description and computational difficulty

Two-phase reactive flow can be modeled at different spatial scales. Pore-scale approaches are widely used \new{to describe fluid flow, transport of chemical species, and chemical reactions in complex pore geometries}. Lattice Boltzmann methods and pore-scale continuum simulations based on the Stokes or Navier--Stokes equations are examples of such approaches (\cite{chen2015pore, maes2018direct, gao2021two}). In continuum formulations, the fluid motion is coupled with phase-tracking or phase-capturing approaches, such as phase-field or volume-of-fluid methods, together with convection-diffusion-reaction equations for the chemical species. \new{The numerical solution of the resulting coupled systems requires sufficiently fine computational grids to resolve the pore geometry, fluid interfaces, and spatial variations in species concentrations. Moreover, the evolution of fluid interfaces introduces additional computational challenges.} While these approaches provide detailed \new{pore-scale} information, their direct use is often computationally expensive for practical applications at much larger spatial scales. This motivates the development of macroscopic models that approximate the effective behavior of two-phase reactive flow in large-scale simulations.

% macroscopic models, homogenization

There are various works devoted to macroscopic modeling of two-phase flow, reactive transport, and related coupled processes in porous media (\cite{maheshwari20133, ghommem2015carbonate, sanz2016exposure, korneev2016sequential, chen2019homogenization, bringedal2020phase}). \new{In macroscopic models, the effects of fine-scale heterogeneities are incorporated into effective coefficients and constitutive relations.} Systematic derivations \new{of such models} are often based on homogenization and upscaling techniques, where effective macroscopic equations and coefficients are obtained from pore-scale descriptions (\cite{korneev2016sequential, chen2019homogenization, bringedal2020phase}). \new{One of the challenges in the upscaling of two-phase reactive flow is to account for the heterogeneous distribution of fluid phases and reactive regions within a representative volume element. In particular, different fluid regions can have different flow characteristics, species concentrations, and reaction rates. Moreover, these regions can evolve in time, which introduces additional difficulties in the derivation of macroscopic equations.}

% multicontinuum approaches

\new{Multicontinuum approaches provide a natural framework for modeling such problems.} In multicontinuum methods, the fine-scale heterogeneous structure associated with a macroscopic point is represented by several interacting effective media, called continua (\cite{rubinvstein1948question, bedford1972multi, panasenko2018multicontinuum}). \new{Each continuum is characterized by its own set of macroscopic variables, and the interactions between different continua are described by coupling terms in the macroscopic equations.} This leads to macroscopic models formulated as systems of partial differential equations for continuum variables. Such approaches are widely used in the modeling of fractured porous media and other applications involving high-contrast properties (\cite{barenblatt1960basic, arbogast1990derivation, panasenko1991multicomponent, chai2018efficient}). \new{In this work, the continua are associated with different fluid phases within a representative volume element.}

% multicontinuum homogenization

Multicontinuum homogenization is a systematic approach for deriving multicontinuum macroscopic models (\cite{efendiev2023multicontinuum, chung2024multicontinuum, leung2024some}). \new{The main idea is to construct an expansion of the fine-scale solution in terms of macroscopic continuum variables and their gradients.} The \new{corresponding local} cell solutions \new{capture the effects of continuum averages and gradients and} are obtained from constrained local problems in oversampled representative volume elements. \new{These cell solutions are then used to compute the effective coefficients of the macroscopic equations.} The method has been applied to several classes of problems. \new{For example, in the case of single-phase flow, multicontinuum homogenization leads to macroscopic systems of convection-diffusion-reaction equations} (\cite{efendiev2023multicontinuum}). \new{In the case of poroelasticity, coupled constrained cell problems are employed to derive generalized macroscopic poroelasticity equations} (\cite{ammosov2026multicontinuum}). \new{Multicontinuum homogenization has also been applied to gravity-driven and multiphase pore-scale flows, where different continua can be associated with evolving fluid regions} (\cite{al2025dynamic}). \new{In such problems, the continuum structure is dynamic and depends on the solution of the phase-field or concentration equations.}

% multicontinuum GMsFEM

However, the direct application of multicontinuum homogenization can be difficult for complex systems with \new{a spatially and dynamically varying continuum structure}, such as two-phase reactive flow. In particular, the implementation requires solving specially designed \new{constrained} cell problems. To address \new{these difficulties}, the Multicontinuum Generalized Multiscale Finite Element Method (MC-GMsFEM) was proposed in \cite{kobaisi2026multicontinuum}. This method provides a direct connection between multicontinuum homogenization and \new{the Generalized Multiscale Finite Element Method (GMsFEM)} (\cite{efendiev2013generalized}) by representing multiscale basis functions through average and gradient components. As a result, the fine-scale solution can be approximated in terms of macroscopic \new{continuum} variables and their gradients, as in multicontinuum homogenization. \new{Moreover, the method is naturally embedded within a standard finite element framework, which facilitates its numerical implementation and allows for the systematic derivation of macroscopic equations.} The MC-GMsFEM has already been applied to the upscaling of two-phase immiscible flow \new{in heterogeneous porous media, where different continua are associated with mobile and trapped fluid regions} (\cite{kobaisi2026multicontinuum}).

% present work

\new{In this paper, we continue our earlier studies \cite{kobaisi2026multicontinuum, ammosov2026dynamic} and develop a dynamic multicontinuum homogenization approach for two-phase reactive flow in porous media based on MC-GMsFEM. At the pore scale, we consider the Stokes equations coupled with a convection equation for the phase variable and a convection-diffusion-reaction equation for the chemical species. The fluid viscosity, diffusion and reaction coefficients, and equilibrium concentration depend on the fluid phase. Moreover, we consider the Henry condition at the interface between the two fluid phases, which allows for discontinuities in the concentration field. In our approach, the continua are associated with the fluid phases and are defined using characteristic functions depending on the phase variable. Thus, the continuum structure evolves in time and depends on the solution of the underlying pore-scale problem.}

% multicontinuum formulation and numerical results

\new{The main emphasis of this work is on the derivation of a new multicontinuum macroscopic model for two-phase reactive flow in porous media. To this end, we construct multicontinuum expansions of the fine-scale solution fields using the MC-GMsFEM framework. In particular, for the concentration equation, we introduce an auxiliary concentration variable that is continuous across the interface between the fluid phases. We construct the corresponding multiscale basis functions using constraints such that the macroscopic concentration variables represent the average concentrations of the chemical species in each fluid phase. Using the multicontinuum expansions, we derive a coupled system of macroscopic equations for flow, saturation, and concentration. We also present preliminary numerical results to investigate the accuracy of the derived model by comparing the macroscopic solutions with the corresponding averages of the fine-scale reference solutions.}

% paper organization

The paper has the following structure. \new{Section \ref{sec:pore_scale} introduces the pore-scale mathematical model of two-phase reactive flow. In Section \ref{sec:multicontinuum}, we present the MC-GMsFEM approach and derive the corresponding multicontinuum macroscopic equations. In Section \ref{sec:numerical}, we present numerical results to investigate the accuracy of the derived macroscopic model. Finally, Section \ref{sec:conclusions} summarizes our findings.}

\section{Pore-scale model}\label{sec:pore_scale}

In this section, we \new{present} the pore-scale mathematical model of two-phase reactive flow \new{in porous media}. We consider a slab-type domain $\Omega \subset \mathbb{R}^2$. We assume that $\Omega$ can be represented as $\Omega = \Omega_f \cup \Omega_s$, where $\Omega_f$ and $\Omega_s$ denote the fluid and solid subregions, respectively. \new{We consider two immiscible fluid phases occupying the subregions $\Omega_{f,1}(t)$ and $\Omega_{f,2}(t)$ of $\Omega_f$. The interface between the fluid phases is denoted by $\Gamma_H(t)$. Note that the fluid domain $\Omega_f$ is fixed, while the subregions occupied by different fluid phases evolve in time.} The mathematical model is posed in $\Omega_f$ and is described by the Stokes equations coupled with a convection equation for \new{the} phase variable and a convection-diffusion-reaction \new{equation} for the chemical species. \new{More precisely,} we consider the following system of equations in $\Omega_f$
\begin{equation}\label{eq:fine_model}
\begin{split}
-\div \sigma &= f,\\
\div v &= 0,\\
\frac{\partial \phi}{\partial t} + v \cdot \nabla \phi &= 0,\\
\frac{\partial c}{\partial t} + v \cdot \nabla c
- \div(D(\phi) \nabla c)
+ r(\phi) (c - c_{\mathrm{eq}}(\phi)) &= 0,
\end{split}
\end{equation}
where $v$ and $p$ denote the velocity and pressure fields, $\phi$ is the phase variable distinguishing the two fluid phases, and $c$ is the chemical species concentration. The quantity $c_{\mathrm{eq}}$ denotes the equilibrium concentration, while $D$ and $r$ are the diffusion and reaction coefficients, respectively. The vector $f$ is a prescribed body force, and $\sigma$ is the Cauchy stress tensor, defined by
\[
\sigma = 2 \mu(\phi) \varepsilon(v) - pI, \qquad
\varepsilon(v) = \frac{1}{2}\left(\nabla v+(\nabla v)^T\right),
\]
where $\mu$ denotes the dynamic viscosity \new{and $I$ is the identity tensor}. \new{The concentration equation in \eqref{eq:fine_model} is considered in each fluid phase and is supplemented with the interface conditions described below.}

In this work, the phase variable is used as an advected indicator of the fluid regions. We do not include capillary pressure, surface tension, or diffusive phase-field regularization. However, these effects can be readily incorporated in the proposed framework. \new{In this work, the influence of the phase distribution on the flow and reactive transport processes is taken into account through the phase-dependent coefficients and the Henry interface condition for the chemical species.}

\new{Note that the coupling between the flow and phase transport equations is nonlinear. In particular, the velocity field depends on the spatial distribution of fluid phases through the phase-dependent viscosity, while the evolution of the phase variable is governed by the velocity field. Moreover, the spatial distribution of fluid phases determines the distribution of the diffusion and reaction coefficients and the equilibrium concentration.}

\new{To define the phase-dependent coefficients, we introduce the intervals $I_k$, $k=1,2$, corresponding to different fluid phases. We assume that $\phi \in [0,1]$ and define}
\begin{equation*}
\new{
I_1 = \{\phi : 0 \leq \phi < \phi_*\}, \qquad
I_2 = \{\phi : \phi_* \leq \phi \leq 1\},
}
\end{equation*}
\new{where $\phi_* \in (0,1)$ is a prescribed threshold value. Then, we introduce the corresponding characteristic functions $\psi_k$ according to the values of the phase variable $\phi$, i.e.,}
\begin{equation}\label{eq:psi}
\psi_k(\phi) =
\begin{cases}
  1, & \phi \in I_k,\\
  0, & \text{otherwise}.
\end{cases}
\end{equation}
\new{The subregions occupied by different fluid phases are given by}
\begin{equation*}
\new{
\Omega_{f,k}(t) =
\{x \in \Omega_f : \psi_k(\phi(x,t)) = 1\},
\qquad k=1,2.
}
\end{equation*}
\new{Note that the characteristic functions $\psi_k$ depend on space and time through the phase variable $\phi$. These characteristic functions will be used to define the continua in the derivation of the macroscopic model.}

Then, using these characteristic functions, we define the \new{phase-dependent quantities $\mu$, $D$, $r$, $c_{\mathrm{eq}}$, and $G$} as
\begin{equation}\label{eq:fine_coefficients}
\begin{gathered}
\mu(\phi) = \sum_k \mu_k \psi_k(\phi), \quad
D(\phi) = \sum_k D_k \psi_k(\phi), \quad
r(\phi) = \sum_k r_k \psi_k(\phi), \\
c_{\mathrm{eq}}(\phi) = \sum_k c_{\mathrm{eq}, k} \psi_k(\phi),
\qquad
\new{G(\phi) = \sum_k G_k \psi_k(\phi),}
\end{gathered}
\end{equation}
where $\mu_k$, $D_k$, $r_k$, $c_{\mathrm{eq}, k}$, \new{and $G_k$} are the values of the corresponding quantities in \new{phase} $k$. \new{Here, $G$ is the coefficient associated with the Henry interface condition. We assume that $\mu_k > 0$, $D_k > 0$, $r_k \geq 0$, and $G_k > 0$.}

The system \eqref{eq:fine_model} is supplemented with the following boundary conditions
\begin{equation}\label{eq:fine_bcs}
\begin{split}
v = v_{\mathrm{in}}, \quad
\phi = \phi_{\mathrm{in}}, \quad
c = c_{\mathrm{in}} \quad
&\text{on } \Gamma_{l}, \\
v = v_{\mathrm{out}}, \quad
c = c_{\mathrm{out}} \quad
&\text{on } \Gamma_{r}, \\
v \cdot n = 0, \quad
\tau \cdot (\sigma n) + b_s(\phi) (v \cdot \tau) = 0, \quad
-D \nabla c \cdot n = 0 \quad
&\text{on } \Gamma_{s},
\end{split}
\end{equation}
where $v_{\mathrm{in}}$ and $v_{\mathrm{out}}$ are the prescribed inlet and outlet velocities, $\phi_{\mathrm{in}}$ \new{is the prescribed inlet value of the phase variable, and $c_{\mathrm{in}}$ and $c_{\mathrm{out}}$ are the prescribed inlet and outlet concentrations, respectively. The quantity} $b_s$ is a phase-dependent friction coefficient, \new{and} $n$ and $\tau$ denote the unit outward normal and tangent vectors, respectively. Here, $\Gamma_l$, $\Gamma_r$, and $\Gamma_s$ denote the left, right, and slip boundaries of $\Omega_f$, respectively, such that $\partial \Omega_f = \Gamma_l \cup \Gamma_r \cup \Gamma_s$. \new{On $\Gamma_s$, we impose the Navier slip boundary condition for the velocity field and the no-flux boundary condition for the chemical species. The prescribed inlet and outlet velocities are assumed to satisfy the compatibility condition}
\begin{equation*}
\new{
\int_{\Gamma_l} v_{\mathrm{in}} \cdot n \, ds
+
\int_{\Gamma_r} v_{\mathrm{out}} \cdot n \, ds = 0.
}
\end{equation*}

In addition, we impose the \new{following interface conditions} for the chemical species
\begin{equation}\label{eq:henry}
[D \nabla c \cdot n]_{\Gamma_H} = 0, \qquad
[G c]_{\Gamma_H} = 0,
\end{equation}
where $\Gamma_H$ is the interface between the fluid phases, $n$ is the unit normal vector on $\Gamma_H$ pointing from one phase to the other, \new{and} $[\cdot]_{\Gamma_H}$ denotes the jump across $\Gamma_H$. \new{The first condition describes the continuity of the normal diffusive flux across the interface, while the second condition is known as the Henry condition. In particular, the Henry condition implies that}
\begin{equation*}
\new{
G_1 c_1 = G_2 c_2 \quad \text{on } \Gamma_H,
}
\end{equation*}
\new{where $c_1$ and $c_2$ denote the traces of the concentration field on $\Gamma_H$ from the first and second fluid phases, respectively. Thus, in general, the concentration field is discontinuous across the interface between the fluid phases.}

\new{To avoid dealing with discontinuous concentration fields, we introduce a continuous auxiliary concentration variable following \cite{reusken2009nitsche}.} In particular, we introduce the auxiliary quantities
\begin{equation}\label{eq:auxiliary_quantities}
\tilde{c} = G c, \qquad
\tilde{c}_{\mathrm{eq}} = G c_{\mathrm{eq}}, \qquad
\tilde{D} = \frac{D}{G}, \qquad
\tilde{r} = \frac{r}{G}.
\end{equation}
\new{Since the coefficient $G$ is piecewise constant in the fluid phases and is transported with the phase variable, we have}
\begin{equation*}
\new{
\frac{\partial G}{\partial t} + v \cdot \nabla G = 0.
}
\end{equation*}
\new{Consequently, within each fluid phase, we obtain}
\begin{equation*}
\new{
\frac{\partial c}{\partial t} + v \cdot \nabla c =
G^{-1}\left(
\frac{\partial \tilde{c}}{\partial t}
+ v \cdot \nabla \tilde{c}
\right), \qquad
D \nabla c = \tilde{D} \nabla \tilde{c}.
}
\end{equation*}
\new{Moreover, the reaction term can be written as}
\begin{equation*}
\new{
r(c-c_{\mathrm{eq}}) =
\tilde{r}(\tilde{c}-\tilde{c}_{\mathrm{eq}}).
}
\end{equation*}
As a result, we obtain the following transformed problem
\begin{equation}\label{eq:transformed_concentration}
\begin{split}
G^{-1} \frac{\partial \tilde{c}}{\partial t}
+ G^{-1} v \cdot \nabla \tilde{c}
- \div(\tilde{D} \nabla \tilde{c})
+ \tilde{r} (\tilde{c} - \tilde{c}_{\mathrm{eq}}) &= 0,\\
[\tilde{D} \nabla \tilde{c} \cdot n]_{\Gamma_H} &= 0,\\
[\tilde{c}]_{\Gamma_H} &= 0.
\end{split}
\end{equation}

\new{Note that the auxiliary concentration $\tilde{c}$ is continuous across the interface between the fluid phases. This allows us to employ standard continuous finite element spaces for the approximation of the auxiliary concentration. The physical concentration can be recovered using $c = G^{-1}\tilde{c}$. The corresponding boundary conditions for the auxiliary concentration are given by}
\begin{equation*}
\new{
\tilde{c} = G c_{\mathrm{in}} \quad \text{on } \Gamma_l,
\qquad
\tilde{c} = G c_{\mathrm{out}} \quad \text{on } \Gamma_r,
\qquad
-\tilde{D} \nabla \tilde{c} \cdot n = 0
\quad \text{on } \Gamma_s.
}
\end{equation*}

Finally, we impose the following initial conditions for the phase variable and the auxiliary concentration
\begin{equation}\label{eq:fine_ics}
\phi|_{t = t_0} = \phi_0, \qquad
\tilde{c}|_{t = t_0} = \tilde{c}_0 \quad \text{in } \Omega_f,
\end{equation}
where $\phi_0$ and $\tilde{c}_0$ are the initial values of the corresponding fields. \new{Here, $\tilde{c}_0 = G(\phi_0)c_0$, where $c_0$ denotes the initial concentration of the chemical species.}

\section{Macroscopic model}\label{sec:multicontinuum}

This section presents the derivation of the macroscopic model for two-phase reactive flow. \new{Before proceeding with the derivation, let us clarify the relation between the multicontinuum (MC) formulation and its numerical implementation. As discussed in \cite{kobaisi2026multicontinuum}, the representation of the multiscale basis functions in terms of their average and gradient parts establishes a connection between the multiscale finite element approximation and the multicontinuum expansion. This connection allows us to derive the macroscopic equations and provides a natural way to implement the resulting MC models numerically using MC-GMsFEM. In particular, one can directly employ the constructed multiscale basis functions to solve the coarse-scale problems without explicitly computing the effective properties appearing in the macroscopic equations.}

\new{For completeness, we first present the main steps in the derivation of the macroscopic flow and saturation equations following \cite{al2025dynamic,kobaisi2026multicontinuum}. Then, we derive the macroscopic equations for reactive transport. Finally, we formulate the auxiliary problems for the construction of the multiscale basis functions.}

\subsection{\new{Macroscopic flow and saturation equations}}

\paragraph{\new{Flow equations.}} In the flow equation, we consider a single-continuum pressure formulation
with a smooth pressure $p_0$. \new{We represent the multiscale basis
functions for the velocity field as}
\[
 \varphi_i^{v,j}=N_i^v \overline{\Phi}_0^j+M_i^v \cdot \nabla \overline{\Phi}_0^j,
\]
where \new{$\overline{\Phi}_0^j$ is a coarse-grid partition-of-unity function.
The auxiliary functions $N_i^v$ are obtained by solving constrained
Stokes problems with continuum average constraints.
The functions $M_i^v$ vanish on the boundaries
of the coarse blocks.} Then, using these multiscale basis functions,
we obtain
\begin{equation}\label{eq:mc_velocity_expansion}
 v=\sum_{i,j}\varphi_i^{v,j}v_i^j
 =\sum_i\left(N_i^v V_i+M_i^v\cdot\nabla V_i\right),
\end{equation}
where $V_i=\sum_j v_i^j \overline{\Phi}_0^j$.
\new{Note that in the flow problem, trapped regions of a fluid phase
can be considered as separate continua.}

We have the following variational formulation of the Stokes equations
\begin{equation}\label{eq:mc_stokes_weak}
 \int_{\Omega_f}2\mu\,\varepsilon(v):\varepsilon(w)
 +\int_{\Gamma_s}b_s\,v_\tau\cdot w_\tau
 +\int_{\Omega_f}\nabla p_0\cdot w
 =\int_{\Omega_f}f\cdot w
\end{equation}
with $\nabla\cdot v=0$, \new{where $w$ is a test function that vanishes on $\Gamma_l$ and $\Gamma_r$ and satisfies $w \cdot n = 0$ on $\Gamma_s$, and the subscript $\tau$ denotes the tangential component. For the test
function, we use the expansion}
\[
 \new{w=N_j^v W_j+M_j^v\cdot\nabla W_j,}
\]
\new{where $W_j$ are the macroscopic test functions. Here and below,
we assume summation over repeated indices unless otherwise stated.}

\new{Differentiating the velocity expansion \eqref{eq:mc_velocity_expansion} and neglecting the terms containing second-order spatial derivatives of the macroscopic velocities, we obtain}
\begin{equation*}
\new{
\nabla v = \nabla(N_i^v V_i + M_i^v \cdot \nabla V_i)
\approx (\nabla N_i^v)V_i + B_i^v \nabla V_i,
}
\end{equation*}
\new{where $B_i^v = N_i^v I + \nabla M_i^v$ or, more precisely, in the index form, $B_i^{v,lmrn} = N_i^{v,lr}\delta_{mn} + \nabla_n M_i^{v,lmr}$. A similar expansion holds for $\nabla w$. Note that, in our numerical experiments (Section~\ref{sec:numerical}), the neglected terms vanish identically in the interior of each coarse block, since the macroscopic velocities are piecewise linear in $x_1$ and independent of $x_2$. Thus, we have}
\begin{equation*}
\new{
\varepsilon(v) \approx \varepsilon(N_i^v)V_i + \varepsilon(B_i^v)\nabla V_i.
}
\end{equation*}

\new{Next, we substitute the expansions into \eqref{eq:mc_stokes_weak}
and split the integrals over the coarse blocks $K$. Assuming that the
macroscopic variables and their gradients vary slowly within each
coarse block, we approximate them by their values at the center of $K$.
Collecting the terms containing $V_i W_j$, $\nabla V_i\,W_j$,
$V_i\nabla W_j$, and $\nabla V_i\nabla W_j$, we obtain}
\[
 \new{\begin{aligned}
 \int_{\Omega_f}2\mu\,\varepsilon(v):\varepsilon(w)
 +\int_{\Gamma_s}b_s\,v_\tau\cdot w_\tau &=
 \sum_K \left(\int_{K\cap\Omega_f}2\mu\,\varepsilon(v):\varepsilon(w)
 +\int_{\overline K\cap\Gamma_s}b_s\,v_\tau\cdot w_\tau\right)\\
 &\approx
 \sum_K |K|\left(\alpha_{ij}^v V_i W_j+\gamma_{ij}^v\nabla V_i\,W_j
 +\gamma_{ji}^v V_i\nabla W_j
 +\theta_{ij}^v\nabla V_i\cdot\nabla W_j\right).
 \end{aligned}}
\]
\new{For example, the coefficient corresponding to the product of
the macroscopic velocities and test functions is given by}
\[
 \new{\alpha_{ij}^v=\frac{1}{|K|}\left(
 \int_{K\cap\Omega_f}2\mu\,\varepsilon(N_i^v):\varepsilon(N_j^v)
 +\int_{\overline K\cap\Gamma_s}
 b_s\,(N_i^v)_\tau\cdot(N_j^v)_\tau\right).}
\]
\new{To compute $\gamma_{ij}^v$, we use the terms containing $\nabla V_i$
in the expansion of $\varepsilon(v)$ and the corresponding gradient
correction in the slip term. For $\theta_{ij}^v$, we use the gradient
terms in both the velocity and test function expansions.}

\new{Following \cite{kobaisi2026multicontinuum}, we approximate
the pressure term by}
\[
 \new{\int_{K \cap \Omega_f}\nabla p_0\cdot
 (N_j^v W_j+M_j^v\cdot\nabla W_j)
 \approx \int_{K \cap \Omega_f}\nabla p_0\cdot N_j^v W_j
 \approx |K| (\rho_j^v \nabla p_0)\cdot W_j,}
\]
where $\rho_j^v=\frac{1}{|K|}\int_{K\cap\Omega_f}(N_j^v)^T.$

\new{As a result, we obtain the following macroscopic variational
formulation}
\[
 \new{\begin{aligned}
 &\int_\Omega\left(\alpha_{ij}^v V_i+\gamma_{ij}^v\nabla V_i
 +\rho_j^v\nabla p_0\right)W_j
 +\int_\Omega\left(\gamma_{ji}^v V_i+
 \theta_{ij}^v\nabla V_i\right)\cdot\nabla W_j\\
 &\qquad=\int_\Omega F_j^v W_j+
 \int_\Omega\overline F_j\cdot\nabla W_j,
 \end{aligned}}
\]
where the body forces are defined as
\[F_j^v=\frac{1}{|K|}\int_{K\cap\Omega_f} f\cdot N_j^v,\quad
 \overline F_j=\frac{1}{|K|}\int_{K\cap\Omega_f} f\cdot M_j^v.\]

\new{Integrating by parts, we obtain the following macroscopic momentum equations}
\begin{equation}\label{eq:mc_flow}
 \alpha_{ij}^v V_i-\nabla\cdot(\theta_{ij}^v\nabla V_i)
 +\gamma_{ij}^v\nabla V_i-\nabla\cdot(\gamma_{ji}^v V_i)
 +\rho_j^v\nabla p_0=F_j^v-\nabla\cdot\overline F_j.
\end{equation}

\new{Since we consider a single pressure continuum, we derive the macroscopic incompressibility equation by integrating $\nabla\cdot v=0$ over the fluid region of each coarse block $K$. Using the expansion of the velocity gradient, we obtain}
\begin{equation}\label{eq:mc_div}
 \alpha_i^p\cdot V_i+\gamma_i^p:\nabla V_i=0,
\end{equation}
\new{where the corresponding effective properties are given in the index form by}
\[
 \new{\alpha_i^{p,l}=\frac{1}{|K|}\int_{K\cap\Omega_f}
 \nabla_r N_i^{v,lr},\qquad
 \gamma_i^{p,lm}=\frac{1}{|K|}\int_{K\cap\Omega_f}
 \left(N_i^{v,lm}+\nabla_r M_i^{v,lmr}\right).}
\]

\paragraph{\new{Saturation equations.}} The derivation of the saturation equations follows those presented in \cite{al2025dynamic,kobaisi2026multicontinuum}. For this purpose, we use the expansions
\begin{equation*}
\phi = N_k^\phi S_k, \quad v= N_j^v V_j + M_j^{v} \cdot \nabla V_j
\end{equation*}
and obtain the following
\begin{equation}\label{eq:mc_saturation}
\eta_k^s \frac{\partial S_k}{\partial t} + \nabla_n(\gamma_{jk}^{s, nl} V_j^l S_k) + \nabla_n(\theta_{jk}^{s,nlr} \nabla_r V_j^l S_k) = 0,
\end{equation}
\new{where there is no summation over $k$, and $\eta_k^s$, $\gamma_{jk}^s$, and $\theta_{jk}^s$ are the corresponding effective coefficients.}
Note that one can neglect \new{the higher-order spatial term} if convective effects are dominant and consider simplified auxiliary functions $N_k^\phi$.

\subsection{\new{Macroscopic concentration equations}} 

Let us now consider the derivation of the concentration equations. The variational formulation of the transformed concentration equation \eqref{eq:transformed_concentration} \new{is given by}
\begin{equation}\label{eq:transformed_concentration_var_form}
\int_{\Omega_f} G^{-1} \frac{\partial \tilde{c}}{\partial t} q
+ \int_{\Omega_f} G^{-1} v \cdot \nabla \tilde{c} q
+ \int_{\Omega_f} \tilde{D} \nabla \tilde{c} \cdot \nabla q
+ \int_{\Omega_f} \tilde{r} \tilde{c} q = \int_{\Omega_f} \tilde{r} \tilde{c}_{\mathrm{eq}} q,
\end{equation}
\new{where the test function $q$ vanishes on $\Gamma_l$ and $\Gamma_r$.
The interface terms cancel due to the continuity of $q$ and the
normal diffusive flux across $\Gamma_H$.}

The multicontinuum auxiliary functions $N_i^c$ are constructed by
solving \new{constrained problems following \cite{kobaisi2026multicontinuum}.
We present the auxiliary problems in a separate subsection. Here,
we recall the average constraints used in the derivation. For each
coarse block $K$, we have}
\[
 \int_{K\cap\Omega_f}N_i^c\psi_j
 =\delta_{ij}\int_{K\cap\Omega_f}G\psi_j
 \new{=\delta_{ij}G_j\int_{K\cap\Omega_f}\psi_j,}
\]
\new{where $i$ and $j$ are fixed and $G_j$ is the value of $G$ in
phase $j$.}

Next, we \new{introduce the gradient corrections}
$z_i^{c,j}=M_i^c\cdot\nabla\Phi_0^j$ \new{(see \cite{kobaisi2026multicontinuum})}.
\new{These gradient corrections vanish on the boundaries of the coarse blocks
and have zero average in each phase, i.e.,}
\[
 \new{\int_{K\cap\Omega_f}z_i^{c,j}\psi_k=0
 \quad\text{for each }i,j,k.}
\]
Then, the MC-GMsFEM basis functions are constructed as
\[
 \varphi_i^{c,j}=N_i^c\Phi_0^j+z_i^{c,j}
 =N_i^c\Phi_0^j+M_i^c\cdot\nabla\Phi_0^j.
\]

We will expand the auxiliary concentration $\tilde{c}$ using $N_i^c$ and $M_i^c$ and the velocity $v$ using $N_i^v$ and $M_i^v$ as follows
\begin{equation}\label{eq:c_v_expansions}
\tilde{c} = N_i^c C_i + M_i^c \cdot \nabla C_i, \quad
v = N_k^v V_k + M_k^{v} \cdot \nabla V_k,
\end{equation}
or, more precisely, in the index form
\begin{equation}\label{eq:c_v_expansions_index}
\tilde{c} = N_i^c C_i + M_i^{c, m} \nabla_m C_i, \quad
v_r = N_k^{v, lr} V_{k}^{l} + M_k^{v, lmr} \nabla_m V_{k}^{l},
\end{equation}
where we assume summation over repeated indices.
\new{Here $i$ and $j$ correspond to the concentration continua,
while $k$ corresponds to the velocity continua.}

\new{Let us explain the choice of the average constraints. Since
$c=G^{-1}\tilde c$, for a fixed phase $j$ present in $K$, we obtain}
\[
 \new{\begin{aligned}
 \int_{K\cap\Omega_f}c\psi_j
 &=G_j^{-1}\int_{K\cap\Omega_f}\tilde c\psi_j\\
 &\approx G_j^{-1}\sum_i C_i\int_{K\cap\Omega_f}N_i^c\psi_j
 =C_j\int_{K\cap\Omega_f}\psi_j.
 \end{aligned}}
\]
\new{Here we approximate $C_i$ by its value at the center of $K$
in the average part of the expansion. The gradient correction has
zero average in each phase.} With these constraints, the macroscopic
unknown $C_i$ represents the phase-average of the physical
concentration $c$ in continuum $i$, rather than the average of the
transformed concentration $\tilde c$.

Based on \cite{kobaisi2026multicontinuum}, we can approximate the gradients as
\begin{equation}\label{eq:grad_c_expansions}
\nabla \tilde{c} \approx \nabla N_i^c C_i + B_i^c \nabla C_i, \quad
B_i^c = N_i^c I + \nabla M_i^c,
\end{equation}
or in the index form
\begin{equation}\label{eq:grad_c_expansions_index}
\nabla_d \tilde{c} \approx \nabla_d N_i^c C_i + B_i^{c, md} \nabla_m C_i, \quad
B_i^{c, md} = N_i^c \delta_{md} + \nabla_d M_i^{c, m}.
\end{equation}
Note that we ignore higher-order terms including the second order derivatives of macroscopic variables.

In addition, we introduce the expansions of the test functions as follows
\begin{equation}\label{eq:q_grad_q_expansions}
q = N_j^c Q_j + M_j^c \cdot \nabla Q_j, \quad
\nabla q \approx \nabla N_j^c Q_j + B_j^c \nabla Q_j,
\end{equation}
or
\begin{equation}\label{eq:q_grad_q_expansions_index}
q = N_j^c Q_j + M_j^{c, n} \nabla_n Q_j, \quad
\nabla_d q \approx \nabla_d N_j^c Q_j + B_j^{c, nd} \nabla_n Q_j.
\end{equation}

\new{In the following derivation, we assume that the macroscopic
variables and their gradients vary slowly within each coarse block.
We use their values at the center of $K$ when evaluating the block
integrals. Since the macroscopic equations are posed in $\Omega$,
the effective coefficients are normalized by $|K|$.}

Let us first consider the diffusion term of
\eqref{eq:transformed_concentration_var_form}.
\new{Substituting the gradient expansions from
\eqref{eq:grad_c_expansions_index} and
\eqref{eq:q_grad_q_expansions_index}, we obtain}
\begin{equation}\label{eq:c_diff_mc_appr}
\begin{aligned}
&\int_{\Omega_f}\tilde D\nabla_d\tilde c\,\nabla_d q\\
&\quad\approx\sum_K\int_{K\cap\Omega_f}\tilde D\Big[
 (\nabla_d N_i^c\nabla_d N_j^c)C_iQ_j
 +(\nabla_d N_i^c B_j^{c,nd})C_i\nabla_n Q_j\\
&\qquad\qquad+(B_i^{c,md}\nabla_d N_j^c)\nabla_m C_i Q_j
 +(B_i^{c,md}B_j^{c,nd})\nabla_m C_i\nabla_n Q_j\Big].
\end{aligned}
\end{equation}

\new{For the reaction term, we use the expansions of $\tilde c$ and
$q$ in \eqref{eq:c_v_expansions_index} and
\eqref{eq:q_grad_q_expansions_index}.} As a result, we obtain
\begin{equation}\label{eq:c_react_mc_appr}
\begin{aligned}
&\int_{\Omega_f}\tilde r\tilde c\,q\\
&\quad\approx\sum_K\int_{K\cap\Omega_f}\tilde r\Big[
 C_i Q_j(N_i^c N_j^c)+\nabla_m C_i Q_j(M_i^{c,m}N_j^c)\\
&\qquad\qquad+C_i\nabla_n Q_j(N_i^c M_j^{c,n})
 +\nabla_m C_i\nabla_n Q_j(M_i^{c,m}M_j^{c,n})\Big].
\end{aligned}
\end{equation}

\new{Next, we consider the time-derivative term. The auxiliary functions $N_i^c$ and $M_i^{c,m}$ depend on time through the evolving phase distribution, the velocity, and the coefficients of the auxiliary problems. On time intervals where these functions are differentiable in time, we formally differentiate \eqref{eq:c_v_expansions_index} and obtain}
\[
 \new{\frac{\partial\tilde c}{\partial t}\approx
 N_i^c\frac{\partial C_i}{\partial t}
 +M_i^{c,m}\frac{\partial(\nabla_m C_i)}{\partial t}
 +\frac{\partial N_i^c}{\partial t}C_i
 +\frac{\partial M_i^{c,m}}{\partial t}\nabla_m C_i.}
\]
\new{Multiplying by $G^{-1}q$ and using
\eqref{eq:q_grad_q_expansions_index}, we obtain}
\begin{equation}\label{eq:c_time_mc_appr}
\new{%
\begin{aligned}
&\int_{\Omega_f}G^{-1}\frac{\partial\tilde c}{\partial t}q\\
&\quad\approx\sum_K\int_{K\cap\Omega_f}G^{-1}\Bigg[
 N_i^c N_j^c\frac{\partial C_i}{\partial t}Q_j
 +M_i^{c,m}N_j^c\frac{\partial(\nabla_m C_i)}{\partial t}Q_j\\
&\qquad+N_i^c M_j^{c,n}\frac{\partial C_i}{\partial t}\nabla_n Q_j
 +M_i^{c,m}M_j^{c,n}\frac{\partial(\nabla_m C_i)}{\partial t}\nabla_n Q_j\\
&\qquad+\frac{\partial N_i^c}{\partial t}N_j^c C_i Q_j
 +\frac{\partial M_i^{c,m}}{\partial t}N_j^c\nabla_m C_i Q_j\\
&\qquad+\frac{\partial N_i^c}{\partial t}M_j^{c,n} C_i\nabla_n Q_j
 +\frac{\partial M_i^{c,m}}{\partial t}M_j^{c,n}\nabla_m C_i\nabla_n Q_j\Bigg].
\end{aligned}}
\end{equation}

\new{The last four terms in \eqref{eq:c_time_mc_appr} contain the
same products of macroscopic variables and test functions as the
diffusion and reaction terms. Thus, we include these contributions
in the following effective coefficients}
\begin{equation}\label{eq:c_eff_properties_1}
\new{%
\begin{aligned}
\alpha_{ij}^c &= \frac{1}{|K|} \int_{K\cap\Omega_f} \Big(\tilde{D} \nabla_d N_i^c \nabla_d N_j^c + G^{-1} \frac{\partial N_i^c}{\partial t} N_j^c + \tilde{r} N_i^c N_j^c\Big), \\
\gamma_{ij}^{c, m} &= \frac{1}{|K|} \int_{K\cap\Omega_f} \Big(\tilde{D} B_i^{c, md} \nabla_d N_j^c + G^{-1} \frac{\partial M_i^{c, m}}{\partial t} N_j^c + \tilde{r} M_i^{c, m} N_j^c\Big), \\
\rho_{ij}^{c, n} &= \frac{1}{|K|} \int_{K\cap\Omega_f} \Big(\tilde{D} \nabla_d N_i^c B_j^{c, nd} + G^{-1} \frac{\partial N_i^c}{\partial t} M_j^{c, n} + \tilde{r} N_i^c M_j^{c, n}\Big), \\
\theta_{ij}^{c, mn} &= \frac{1}{|K|} \int_{K\cap\Omega_f} \Big(\tilde{D} B_i^{c, md} B_j^{c, nd} + G^{-1} \frac{\partial M_i^{c, m}}{\partial t} M_j^{c, n} + \tilde{r} M_i^{c, m} M_j^{c, n}\Big).
\end{aligned}}
\end{equation}

\new{For the terms containing time derivatives of the macroscopic
concentrations and their gradients, we define}
\begin{equation}\label{eq:c_eff_time}
\new{%
\begin{aligned}
\eta_{ij}^c &= \frac{1}{|K|} \int_{K\cap\Omega_f} G^{-1} N_i^c N_j^c, \quad &
\chi_{ij}^{c, m} &= \frac{1}{|K|} \int_{K\cap\Omega_f} G^{-1} M_i^{c, m} N_j^c, \\
\overline{\chi}_{ij}^{c, n} &= \frac{1}{|K|} \int_{K\cap\Omega_f} G^{-1} N_i^c M_j^{c, n}, \quad &
\Upsilon_{ij}^{c, mn} &= \frac{1}{|K|} \int_{K\cap\Omega_f} G^{-1} M_i^{c, m} M_j^{c, n}.
\end{aligned}}
\end{equation}

\new{Summing \eqref{eq:c_diff_mc_appr}, \eqref{eq:c_react_mc_appr},
and \eqref{eq:c_time_mc_appr} and using
\eqref{eq:c_eff_properties_1} and \eqref{eq:c_eff_time}, we obtain}
\begin{equation}\label{eq:c_diff_react_time_mc_var_form}
\begin{aligned}
 &\int_{\Omega_f}\Big[\tilde D\nabla_d\tilde c\,\nabla_d q+
 G^{-1}\frac{\partial\tilde c}{\partial t}q+\tilde r\tilde c\,q\Big]\\
 &\quad\approx\int_\Omega\Big[\alpha_{ij}^c C_i Q_j + \gamma_{ij}^{c, m} \nabla_m C_i Q_j + \rho_{ij}^{c, n} C_i \nabla_n Q_j + \theta_{ij}^{c, mn} \nabla_m C_i \nabla_n Q_j\\
 &\qquad+\eta_{ij}^c \frac{\partial C_i}{\partial t} Q_j +
\chi_{ij}^{c, m} \frac{\partial (\nabla_m C_i)}{\partial t} Q_j\\
 &\qquad+\overline{\chi}_{ij}^{c, n} \frac{\partial C_i}{\partial t} \nabla_n Q_j +
\Upsilon_{ij}^{c, mn} \frac{\partial (\nabla_m C_i)}{\partial t} \nabla_n Q_j\Big].
\end{aligned}
\end{equation}

Next, we consider the convection term. For this purpose, we substitute
the expansion of $v$ from \eqref{eq:c_v_expansions_index},
\new{the gradient of $\tilde c$} from \eqref{eq:grad_c_expansions_index},
and \new{the expansion of $q$} from \eqref{eq:q_grad_q_expansions_index}
into the convection term. As a result, we arrive at the following
approximation
\begin{equation*}
\begin{aligned}
 &\int_{\Omega_f}G^{-1}v_r\nabla_r\tilde c\,q\\
 &\ \approx\sum_K\int_{K\cap\Omega_f}G^{-1}\Big[
(N_k^{v, lr} \nabla_r N_i^c N_j^c) V_{k}^{l} C_i Q_j +
(N_k^{v, lr} B_i^{c, mr} N_j^c) V_{k}^{l} \nabla_m C_i Q_j\\
&\qquad+(M_k^{v, lsr} \nabla_r N_i^c N_j^c) \nabla_s V_{k}^{l} C_i Q_j +
(M_k^{v, lsr} B_i^{c, mr} N_j^c) \nabla_s V_{k}^{l} \nabla_m C_i Q_j\\
% gradient test function
&\qquad+(N_k^{v, lr} \nabla_r N_i^c M_j^{c, n}) V_{k}^{l} C_i \nabla_n Q_j +
(N_k^{v, lr} B_i^{c, mr} M_j^{c, n}) V_{k}^{l} \nabla_m C_i \nabla_n Q_j\\
&\qquad+(M_k^{v, lsr} \nabla_r N_i^c M_j^{c, n}) \nabla_s V_{k}^{l} C_i \nabla_n Q_j +
(M_k^{v, lsr} B_i^{c, mr} M_j^{c, n}) \nabla_s V_{k}^{l} \nabla_m C_i \nabla_n Q_j
 \Big].
\end{aligned}
\end{equation*}

\new{The first four terms correspond to the average part of the
test function. For these terms, we define}
\begin{equation}\label{eq:c_conv_avg}
\new{%
\begin{aligned}
\zeta_{ikj}^{c, l} &= \tfrac{1}{|K|} \int_{K\cap\Omega_f} G^{-1} N_k^{v, lr} \nabla_r N_i^c N_j^c, \quad &
\xi_{ikj}^{c, lm} &= \tfrac{1}{|K|} \int_{K\cap\Omega_f} G^{-1} N_k^{v, lr} B_i^{c, mr} N_j^c, \\
\iota_{ikj}^{c, ls} &= \tfrac{1}{|K|} \int_{K\cap\Omega_f} G^{-1} M_k^{v, lsr} \nabla_r N_i^c N_j^c, \quad &
\beta_{ikj}^{c, lsm} &= \tfrac{1}{|K|} \int_{K\cap\Omega_f} G^{-1} M_k^{v, lsr} B_i^{c, mr} N_j^c.
\end{aligned}}
\end{equation}
\new{For the gradient part of the test function, we obtain}
\begin{equation}\label{eq:c_conv_grad}
\new{%
\begin{aligned}
\overline{\zeta}_{ikj}^{c, ln} &= \tfrac{1}{|K|} \int_{K\cap\Omega_f} G^{-1} N_k^{v, lr} \nabla_r N_i^c M_j^{c, n}, \quad &
\overline{\xi}_{ikj}^{c, lmn} &= \tfrac{1}{|K|} \int_{K\cap\Omega_f} G^{-1} N_k^{v, lr} B_i^{c, mr} M_j^{c, n}, \\
\overline{\iota}_{ikj}^{c, lsn} &= \tfrac{1}{|K|} \int_{K\cap\Omega_f} G^{-1} M_k^{v, lsr} \nabla_r N_i^c M_j^{c, n}, \quad &
\overline{\beta}_{ikj}^{c, lsmn} &= \tfrac{1}{|K|} \int_{K\cap\Omega_f} G^{-1} M_k^{v, lsr} B_i^{c, mr} M_j^{c, n}.
\end{aligned}}
\end{equation}

\new{Using these coefficients, we obtain}
\begin{equation}\label{eq:c_conv_mc_var_form}
\begin{aligned}
&\int_{\Omega_f}G^{-1}v_r\nabla_r\tilde c\,q\\
&\quad\approx\int_\Omega\Big[
\zeta_{ikj}^{c, l} V_{k}^{l} C_i Q_j +
\xi_{ikj}^{c, lm} V_{k}^{l} \nabla_m C_i Q_j\\
&\qquad+\iota_{ikj}^{c, ls} \nabla_s V_{k}^{l} C_i Q_j +
\beta_{ikj}^{c, lsm} \nabla_s V_{k}^{l} \nabla_m C_i Q_j\\
&\qquad+\overline{\zeta}_{ikj}^{c, ln} V_{k}^{l} C_i \nabla_n Q_j +
\overline{\xi}_{ikj}^{c, lmn} V_{k}^{l} \nabla_m C_i \nabla_n Q_j\\
&\qquad+\overline{\iota}_{ikj}^{c, lsn} \nabla_s V_{k}^{l} C_i \nabla_n Q_j +
\overline{\beta}_{ikj}^{c, lsmn} \nabla_s V_{k}^{l} \nabla_m C_i \nabla_n Q_j\Big].
\end{aligned}
\end{equation}

\new{For the right-hand side of \eqref{eq:transformed_concentration_var_form},
we substitute the expansion of $q$ and obtain}
\begin{equation}\label{eq:c_mc_linear_form}
\begin{aligned}
 \int_{\Omega_f}\tilde r\tilde c_{\mathrm{eq}}q
 &\approx\sum_K\int_{K\cap\Omega_f}\tilde r\tilde c_{\mathrm{eq}}
 \left(N_j^c Q_j+M_j^{c,n}\nabla_n Q_j\right)\\
 &\approx\int_\Omega\left[R_j Q_j+\overline R_j^n\nabla_n Q_j\right],
\end{aligned}
\end{equation}
\new{where}
\[
 \new{R_j=\frac{1}{|K|}\int_{K\cap\Omega_f}\tilde r\tilde c_{\mathrm{eq}}N_j^c,
 \qquad
 \overline R_j^n=\frac{1}{|K|}\int_{K\cap\Omega_f}
 \tilde r\tilde c_{\mathrm{eq}}M_j^{c,n}.}
\]

\new{Combining \eqref{eq:c_diff_react_time_mc_var_form}
and \eqref{eq:c_conv_mc_var_form} with
\eqref{eq:c_mc_linear_form}}, we obtain the following multicontinuum
variational formulation
\begin{equation}\label{eq:c_mc_weak}
\begin{aligned}
 &\int_\Omega\Big[\widehat{\alpha}_{ij}^c C_i Q_j + \widehat{\gamma}_{ij}^{c, m} \nabla_m C_i Q_j + \widehat{\rho}_{ij}^{c, n} C_i \nabla_n Q_j + \widehat{\theta}_{ij}^{c, mn} \nabla_m C_i \nabla_n Q_j\\
 &\qquad+\eta_{ij}^c \frac{\partial C_i}{\partial t} Q_j +
\chi_{ij}^{c, m} \frac{\partial (\nabla_m C_i)}{\partial t} Q_j\\
 &\qquad+\overline{\chi}_{ij}^{c, n} \frac{\partial C_i}{\partial t} \nabla_n Q_j +
\Upsilon_{ij}^{c, mn} \frac{\partial (\nabla_m C_i)}{\partial t} \nabla_n Q_j\Big]\\
 &\qquad=\int_\Omega\Big[R_j Q_j+\overline R_j^n\nabla_n Q_j\Big],
\end{aligned}
\end{equation}
where $\widehat{\alpha}_{ij}^c$, $\widehat{\gamma}_{ij}^{c, m}$, $\widehat{\rho}_{ij}^{c, n}$, and $\widehat{\theta}_{ij}^{c, mn}$ include the corresponding convection parts and depend on the multicontinuum velocities \new{and their gradients}
\begin{equation}\label{eq:c_mc_hatted}
\begin{aligned}
\widehat{\alpha}_{ij}^c &= \alpha_{ij}^c + \zeta_{ikj}^{c, l} V_{k}^{l} + \iota_{ikj}^{c, ls} \nabla_s V_{k}^{l}, \\
\widehat{\gamma}_{ij}^{c, m} &= \gamma_{ij}^{c, m} + \xi_{ikj}^{c, lm} V_{k}^{l} + \beta_{ikj}^{c, lsm} \nabla_s V_{k}^{l}, \\
\widehat{\rho}_{ij}^{c, n} &= \rho_{ij}^{c, n} + \overline{\zeta}_{ikj}^{c, ln} V_{k}^{l} + \overline{\iota}_{ikj}^{c, lsn} \nabla_s V_{k}^{l}, \\
\widehat{\theta}_{ij}^{c, mn} &= \theta_{ij}^{c, mn} + \overline{\xi}_{ikj}^{c, lmn} V_{k}^{l} + \overline{\beta}_{ikj}^{c, lsmn} \nabla_s V_{k}^{l}.
\end{aligned}
\end{equation}

\new{Taking test functions with compact support in $\Omega$ and
integrating by parts the terms containing $\nabla_n Q_j$ in
\eqref{eq:c_mc_weak}, we obtain the following equations in strong
form wherever the coefficients and solutions are sufficiently smooth}
\begin{equation}\label{eq:mc_concentration_index}
\begin{split}
&\widehat{\alpha}_{ij}^c C_i
+ \widehat{\gamma}_{ij}^{c, m} \nabla_m C_i
- \nabla_n (\widehat{\rho}_{ij}^{c, n} C_i)
- \nabla_n (\widehat{\theta}_{ij}^{c, mn} \nabla_m C_i)\\
&+\eta_{ij}^c \frac{\partial C_i}{\partial t}
+ \chi_{ij}^{c, m} \frac{\partial (\nabla_m C_i)}{\partial t}
- \nabla_n (\overline{\chi}_{ij}^{c, n} \frac{\partial C_i}{\partial t})
- \nabla_n (\Upsilon_{ij}^{c, mn} \frac{\partial (\nabla_m C_i)}{\partial t})\\
&= R_j - \nabla_n \overline{R}_j^n,
\end{split}
\end{equation}
or
\begin{equation}\label{eq:mc_concentration}
\begin{split}
&
\widehat{\alpha}_{ij}^c C_i
+
\widehat{\gamma}_{ij}^c \cdot \nabla C_i
-
\nabla\cdot\left(\widehat{\rho}_{ij}^c C_i\right)
-
\nabla\cdot\left(\widehat{\theta}_{ij}^c \nabla C_i\right)
\\
&+
\eta_{ij}^c \frac{\partial C_i}{\partial t}
+
\chi_{ij}^c \cdot
\frac{\partial \nabla C_i}{\partial t}
-
\nabla\cdot\left(
\overline{\chi}_{ij}^c
\frac{\partial C_i}{\partial t}
\right)
-
\nabla\cdot\left(
\Upsilon_{ij}^c
\frac{\partial \nabla C_i}{\partial t}
\right)
\\
&=
R_j-\nabla\cdot\overline{R}_j .
\end{split}
\end{equation}

In this way, the full macroscopic model of two-phase reactive flow \new{is given by} \eqref{eq:mc_flow}, \eqref{eq:mc_div}, \eqref{eq:mc_saturation}, and \eqref{eq:mc_concentration}.

\subsection[Construction of multiscale basis functions]{\new{Construction of multiscale basis functions}}\label{sec:mc_auxiliary_problems}

\new{Let us now consider the construction of the multiscale basis functions for velocity and concentration used in our numerical experiments. We first introduce some notation common to both constructions.} Let $\Omega = (0, L_1) \times (0, L_2)$ be a slab-type domain, and let $\Omega_f = \Omega \setminus \Omega_s$. \new{We partition $\Omega$ into $n_c^H \times 1$ coarse blocks and denote the corresponding coarse grid by $\mathcal{T}_H$. Each coarse block is given by} $K_r = (x_{r-1}, x_r) \times (0, L_2)$, $r=1,\dots,n_c^H$, \new{where $x_r=rH$ and $H=L_1/n_c^H$. For a given coarse neighborhood $\omega$, we introduce a general notation $\omega^*$, which may denote $\omega$ or an oversampled extension of $\omega$, or the entire domain $\Omega$. In addition, we denote by $\omega^f = \omega \cap \Omega_f$ and $\omega^{*f} = \omega^* \cap \Omega_f$ the corresponding fluid regions. Note that, in the case of $\omega^* \neq \Omega$, we consider the auxiliary functions obtained by solving the cell problems in local domains as local approximations of the corresponding global auxiliary functions. For this reason, we omit the superscript $l$ in the notation for $N_i^v$ and $N_i^c$.}

\paragraph{\new{Flow multiscale basis functions.}}

\new{For the construction of the velocity basis functions, we consider the set $\mathcal{E}_H$ of all vertical edges of the coarse grid $\mathcal{T}_H$, including those on the boundary of $\Omega$. To each coarse edge $E_l \in \mathcal{E}_H$, we associate a coarse neighborhood $\omega_{E_l}$ consisting of the coarse blocks that share this edge}
\[
    \omega_{E_l}
    =
    \bigcup
    \left\{
    K_j \in \mathcal{T}_H:
    E_l \subset \partial K_j
    \right\}.
\]
\new{Following the notation introduced above, we denote the corresponding oversampled or global domain by $\omega_{E_l}^{*}$ and the fluid regions of $\omega_{E_l}$ and $\omega_{E_l}^{*}$ by $\omega_{E_l}^f$ and $\omega_{E_l}^{*f}$, respectively.}

\new{We first construct the auxiliary functions $N_i^v$ in $\omega_{E_l}^{*f}$. For each continuum $i$ and each velocity direction $s=1,2$, we seek a vector-valued function} $N_{i}^{v,s} = (N_{i}^{v,s1}, N_{i}^{v,s2})$. \new{To this end, we consider the Stokes equations supplemented with average constraints on the coarse edges and compatibility conditions in each coarse block. More precisely, we formulate the following cell problems}
\begin{equation}\label{eq:two_phase_N_i}
\begin{split}
&\int_{\omega_{E_l}^{*f}} 2\mu\,\varepsilon(N_{i}^{v, s}):\varepsilon(w) 
+ \int_{\Gamma_s \cap \overline{\omega}_{E_l}^{*f}} b_s (N_{i}^{v, s})_\tau \cdot w_\tau
- \int_{\omega_{E_l}^{*f}} \varrho_{i}^{v,s} \nabla \cdot w 
- \sum_{E_r \in \mathcal{E}_H (\omega_{E_l}^{*})} \sum_{j} \Lambda_{ij}^{v,sr} \int_{E_r \cap \overline{\omega}_{E_l}^{*f}} \psi_j w
= 0,\\
&\int_{\omega_{E_l}^{*f}} \div (N_{i}^{v, s}) q - \sum_{K_d \subset \omega_{E_l}^{*}} \Theta_{i}^{v,ds} \int_{K_d \cap \omega_{E_l}^{*f}} q = 0,\\
&\int_{E_r \cap \overline{\omega}_{E_l}^{*f}} N_{i}^{v, s} \psi_j = e_s \delta_{ij} \int_{E_r \cap \overline{\omega}_{E_l}^{*f}} \psi_j, \qquad \forall E_r \in \mathcal{E}_H(\omega_{E_l}^*),\\
&\sum_{E \in \mathcal{E}_H(K_d)} \int_{E \cap \overline{\omega}_{E_l}^{*f}} N_{i}^{v, s} \cdot \tilde{n}^d - \Theta_{i}^{v,ds} |K_d \cap \omega_{E_l}^{*f}| = 0, \qquad \forall K_d \subset \omega_{E_l}^*,
\end{split}
\end{equation}
where $e_s$ is the $s$-th column of the identity matrix $I_2$, \new{and $\tilde{n}^{d}$ denotes the outward unit normal vector to the coarse block $K_d$ on $\partial K_d \cap \overline{\omega}_{E_l}^{*f}$. We introduce the Lagrange multipliers $\Lambda_{ij}^{v,sr}$ and $\Theta_{i}^{v,ds}$ to impose the average constraints on the coarse edges and the compatibility conditions in the coarse blocks, respectively. For any subdomain $\mathcal{D} \subseteq \Omega$, we use the notation $\mathcal{E}_H(\mathcal{D})$ for the set of vertical coarse edges contained in $\overline{\mathcal{D}}$, i.e.,} $\mathcal{E}_H(\mathcal{D}) = \{ E \in \mathcal{E}_H: E \subset \overline{\mathcal{D}} \}$.

\new{Next, we construct the multiscale basis functions for velocity in the coarse neighborhood $\omega_{E_l}^f$. Recall that these functions admit the following representation} $\varphi_{i}^{v,ls} = N_{i}^{v,s} \overline{\Phi}_0^l + M_{i}^{v,s} \cdot \nabla \overline{\Phi}_0^l$. \new{In our numerical experiments, we use edge-based piecewise linear partition-of-unity functions $\overline{\Phi}_0^l$ associated with the coarse edges $E_l$. Note that we can avoid the explicit computation of the auxiliary functions $M_{i}^{v,s}$ and directly determine $\varphi_{i}^{v,ls}$ by solving the following local problem}
\begin{equation}\label{eq:two_phase_phi_i}
\begin{split}
&\int_{\omega_{E_l}^{f}} 2\mu\,\varepsilon(\varphi_{i}^{v, ls}):\varepsilon(w) 
+ \int_{\Gamma_s \cap \overline{\omega}_{E_l}^{f}} b_s (\varphi_{i}^{v, ls})_\tau \cdot w_\tau
- \int_{\omega_{E_l}^{f}} \tilde{\varrho}_{i}^{v,ls} \nabla \cdot w = 0,\\
&\int_{\omega_{E_l}^{f}} \div (\varphi_{i}^{v, ls}) q = \sum_{K_d \subset \omega_{E_l}} g_{is}^{v,ld} \int_{K_d \cap \omega_{E_l}^{f}} q,\\
&\varphi_{i}^{v, ls}|_{E \cap \overline{\omega}_{E_l}^f} = (N_{i}^{v, s} \overline{\Phi}_0^l)|_{E \cap \overline{\omega}_{E_l}^f}, \quad \forall E \in \mathcal{E}_H (\omega_{E_l}),
\end{split}
\end{equation}
where $g_{is}^{v,ld}$ is determined by the compatibility condition $g_{is}^{v,ld} = \frac{1}{|K_d \cap \omega_{E_l}^f|} \int_{E_l \cap \overline{\omega}_{E_l}^f} N_{i}^{v, s} \cdot \tilde{n}^d$.
 
\new{Alternatively, we can approximate the multiscale basis functions $\varphi_{i}^{v,ls}$ by restricting the auxiliary problems \eqref{eq:two_phase_N_i} to the coarse neighborhood $\omega_{E_l}^f$. In this case, we impose the average constraints only on the edge $E_l$ and prescribe homogeneous Dirichlet boundary conditions on the remaining coarse edges, i.e., on} $\bigcup_{\widetilde{E} \in \mathcal{E}_H (\omega_{E_l}) \setminus \{E_l\}} (\widetilde{E} \cap \overline{\omega}_{E_l}^f)$. \new{In our numerical experiments, we refer to this approach as the local approach. For the pressure, we use standard piecewise constant basis functions on the coarse grid.}

\paragraph{\new{Concentration multiscale basis functions.}}

\new{For the construction of the concentration basis functions, we associate a coarse neighborhood $\omega_l$ with each coarse node $x_l^H$. More precisely, we define $\omega_l$ as the union of the coarse blocks adjacent to $x_l^H$, i.e.,}
\[
    \omega_{l}
    =
    \bigcup
    \left\{
    K_j \in \mathcal{T}_H:
    x_l^H \in \partial K_j
    \right\}.
\]
\new{As in the case of flow, we first construct the auxiliary functions $N_i^c$ in $\omega_l^*$. However, in this case, we impose the average constraints over the coarse blocks. To this end, we consider the following constrained problem}
\begin{equation}\label{eq:Ni_parabolic}
\begin{split}
&\int_{\omega_l^{*f}} G^{-1} (v \cdot \nabla N_i^c)\, q
+ \int_{\omega_l^{*f}} \tilde{D} \nabla N_i^c \cdot \nabla q
+ \int_{\omega_l^{*f}} \tilde{r} N_i^c q
- \sum_{K_d \subset \omega_l^*} \sum_j \Lambda_{ij}^{c,ld} \int_{K_d \cap \omega_l^{*f}} \psi_j q = 0,\\
&\int_{K_d \cap \omega_l^{*f}} N_i^c\psi_j
=\delta_{ij}\int_{K_d \cap \omega_l^{*f}} G \psi_j,
\quad \forall j,\quad \forall K_d\subset\omega_l^*,
\end{split}
\end{equation}
where $\Lambda_{ij}^{c,ld}$ are Lagrange multipliers for imposing the average constraints\new{, and $v$ is the velocity at the current time step, given by either the reference or the multicontinuum velocity.} \new{One can also consider a space-time approach for the construction of auxiliary functions \cite{alkobaisi2026spacetime}.}

\new{Next, we introduce the local correction functions $z_i^{c,l}$ to account for the contributions of the macroscopic concentration gradients. We determine these functions in each coarse neighborhood $\omega_l$ by solving the following local problem with zero average constraints in each continuum of each coarse block}
\begin{equation}\label{eq:Mi_parabolic}
\begin{split}
&\int_{\omega_l^f} G^{-1} \big(v \cdot \nabla (z_i^{c,l} + N_i^c \Phi_0^l)\big)\, q
+ \int_{\omega_l^f} \tilde{D} \nabla (z_i^{c,l} + N_i^c \Phi_0^l) \cdot \nabla q
+ \int_{\omega_l^f} \tilde{r} (z_i^{c,l} + N_i^c \Phi_0^l)\, q \\
&- \sum_{K_d \subset \omega_l} \sum_j \Theta_{ij}^{c,ld} \int_{K_d \cap \omega_l^f} \psi_j q = 0,\\
&\int_{K_d \cap \omega_l^f} z_i^{c,l} \psi_j=0,
\quad \forall j,\quad \forall K_d\subset\omega_l,\\
&z_i^{c,l}|_{\partial K_d \cap \overline{\omega}_l^f}=0,
\quad \forall K_d\subset\omega_l,
\end{split}
\end{equation}
where $\Theta_{ij}^{c,ld}$ are Lagrange multipliers associated with the zero average constraints, and $\Phi_0^l$ is the standard \new{vertex-based} hat function.

\new{Finally, combining the auxiliary functions $N_i^c$ with the corresponding local corrections $z_i^{c,l}$, we obtain the multiscale basis functions for concentration}
\begin{equation*}
\varphi_i^{c,l} = N_i^c\Phi_0^l+z_i^{c,l} = N_i^c\Phi_0^l + M_i^c\cdot\nabla\Phi_0^l.
\end{equation*}
\new{Note that, as in the case of flow, this construction allows us to obtain the multiscale basis functions without explicitly computing the auxiliary functions $M_i^c$.}

\section{Numerical results}\label{sec:numerical}

In this section, we \new{present preliminary numerical results to investigate the accuracy of the proposed macroscopic model for a two-dimensional problem of two-phase reactive flow in porous media. In our numerical experiments, we choose the threshold value $\phi_*=0.3$, which gives the following phase intervals}
\[
I_1 = \{\phi: 0 \leq \phi < 0.3\}, \qquad
I_2 = \{\phi: 0.3 \leq \phi \leq 1\}
\]
with the corresponding \new{characteristic functions $\psi_1$ and $\psi_2$ defining the two continua.}

\new{We consider a computational domain} $\Omega = (0.1, 0.9) \times (0, 0.5)$ \new{consisting of the fluid and solid regions, i.e.,} $\Omega = \Omega_f \cup \Omega_s$. \new{To obtain the initial and boundary conditions for the problem in $\Omega$, we perform auxiliary simulations in an extended domain} $\Omega^{\mathrm{ext}} = (0, 1) \times (0, 0.5)$. \new{Initially, the porous medium is filled with the first fluid phase} ($\phi|_{t = 0} = 0$ and $c|_{t = 0} = 0.08$). \new{We inject the second fluid phase through the left boundary of the extended domain by prescribing} $\phi|_{\Gamma_L^{\mathrm{ext}}} = 1$, $c|_{\Gamma_L^{\mathrm{ext}}} = 1$, and $v|_{\Gamma_L^{\mathrm{ext}}} = (1, 0)$. \new{On the right boundary of the extended domain, we impose the zero-traction condition $\sigma n = 0$ and the zero diffusive flux condition $D \nabla c \cdot n = 0$. We choose the time step based on the CFL condition with} $\mathrm{CFL} = 0.5$.

\new{Following \cite{kobaisi2026multicontinuum}, we perform the auxiliary simulations until the fingers of the second fluid phase reach the cross-section $\Gamma_* = \{x \in \Omega_f^{\mathrm{ext}}: x_1 = 0.7\}$, i.e., $\int_{\Gamma_*} \psi_2(\phi) > 0$. We then perform ten additional time steps to allow further development of the fingers. We use the obtained solution distributions restricted to $\Omega_f$ as the initial and boundary conditions for the target problem. We perform the target simulations for 450 time steps.}

\new{For the fine-scale simulations, we discretize both $\Omega_f^{\mathrm{ext}}$ and $\Omega_f$ using unstructured grids with triangular cells. The fine grid for the auxiliary problem consists of $16174$ cells and $8583$ vertices. The fine grid for the target problem is obtained by restricting the former to $\Omega_f$. For the macroscopic simulations, we partition the target domain $\Omega$ into $8 \times 1$ rectangular coarse blocks of uniform size with $H=0.1$.}

\begin{table}[hbt!]
\caption{Parameter values for different fluid phases.}
\label{tabs:parameters}
\centering
\begin{tabular}{c|c|c}
Parameter & Value in phase 1 & Value in phase 2 \\ \hline
$\mu$ & 100 & 1 \\
$D$ & 0.02 & 0.08 \\
$r$ & 0.1 & 5 \\
$G$ & 10 & 1 \\
$c_{\mathrm{eq}}$ & 0.03 & 0.3 \\
\end{tabular}
\end{table}

Table \ref{tabs:parameters} \new{summarizes the values of the phase-dependent parameters used in our numerical experiments. We choose the friction coefficient to be} $b_s(\phi) = \mu(\phi) / l_s$, where \new{$l_s$ denotes the slip length. We set} $l_s = 0.1 d_p$ \new{with} $d_p = 0.036$ \new{being the side length of the rectangular perforations}. \new{In all numerical experiments, we neglect the body force, i.e.,} $f = (0, 0)$.

\new{For the numerical implementation of the derived MC models, we employ MC-GMsFEM. We generate the fine grid using Gmsh \cite{geuzaine2009gmsh} and employ the FEniCS computational package \cite{logg2012automated} for both fine-scale and coarse-scale simulations. We discretize the Stokes equations using Taylor--Hood finite elements and impose the Navier slip condition weakly using Nitsche's method \cite{gjerde2022nitsche}. Since the concentration equation is diffusion-dominated at the fine-grid scale, we use standard continuous piecewise linear finite elements for its discretization. For the transport of the phase variable, we use a Lagrangian--Eulerian particle-mesh method implemented in the LEoPart library \cite{maljaars2021leopart}. Temporal discretizations of the concentration and phase transport equations are based on the backward and forward Euler methods, respectively. We solve the flow, phase transport, and concentration equations in a sequential manner.}

\new{For the macroscopic flow model, we further decompose the first continuum into the connected and trapped regions of the more viscous fluid phase. In particular, we treat the trapped regions, referred to as ganglia, as separate continua, which allows us to account for their individual velocities. The algorithm for identifying and separating ganglia is presented in \cite{kobaisi2026multicontinuum}. Note that, for the macroscopic saturation and concentration equations, we retain the original two continua corresponding to the two physical fluid phases.}

\new{We emphasize that our primary goal is to derive new macroscopic equations for two-phase reactive flow. In the present numerical experiments, we investigate the ability of the derived model to capture the corresponding coarse-scale quantities under the assumption that the characteristic functions $\psi_k$ are available at each time step.} This assumption is natural within the MC-GMsFEM setting presented in \cite{kobaisi2026multicontinuum}, where the continuum functions $\psi_k$ supply the structural characterization used to define the auxiliary multicontinuum functions, construct the multiscale basis functions, identify coarse-scale degrees of freedom, and formulate the corresponding macroscopic model. The development of fully coarse-scale procedures will be studied in future work.

\new{Due to the instability of the considered two-phase flow problem, different runs of the auxiliary simulations can produce different finger patterns. In what follows, we present numerical results for two different finger distributions, referred to as Test 1 and Test 2.}

\new{In both tests, we employ the same formulation for the macroscopic saturation and concentration equations.} For the macroscopic saturation equations, we \new{neglect the higher-order spatial term and set} $N_i^\phi = \frac{|K \cap \Omega_f|}{\int_{K \cap \Omega_f} \psi_i} \psi_i$. \new{Note that we solve the macroscopic saturation equation only for the second continuum and obtain the saturation of the first continuum using the relation $S_1 = 1-S_2$.} 
\new{As discussed in Section \ref{sec:mc_auxiliary_problems}, the auxiliary functions for both velocity and concentration can be computed in local, oversampled, or global domains. In our numerical experiments, we use local domains for the concentration, i.e., $\omega_l^* = \omega_l$. For the velocity, we use the global approach in Test 1 and the local approach in Test 2.}
\new{We obtain the reference multicontinuum concentrations and velocities by averaging the corresponding fine-scale quantities over the continua in the coarse blocks and on the vertical coarse edges, respectively. For the reference saturation of the second phase, we average $\phi\psi_2$ over the fluid region of each coarse block and set $S_1^{\mathrm{ref}}=1-S_2^{\mathrm{ref}}$.}

\subsection*{\new{Test 1}}

\begin{figure}[hbt!]
\centering
\begin{subfigure}[b]{\textwidth}
\centering
\includegraphics[width=0.45\textwidth]{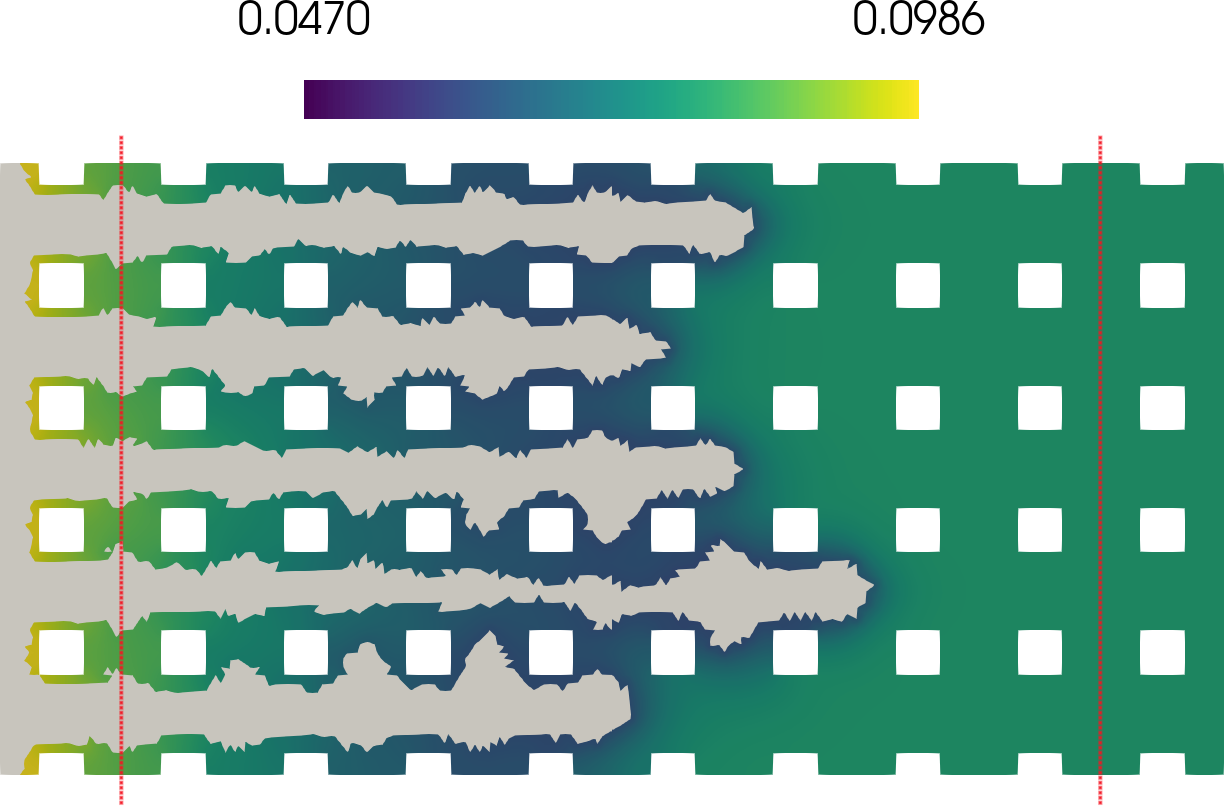}
\includegraphics[width=0.45\textwidth]{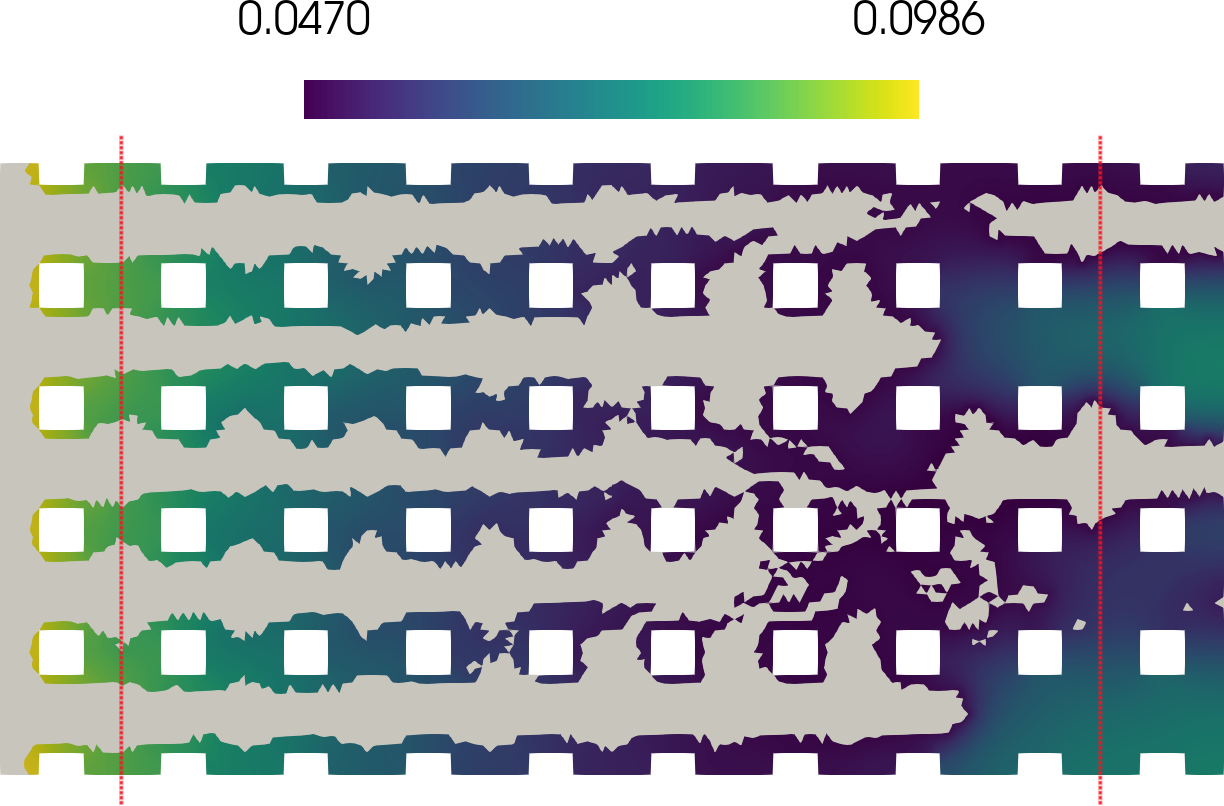}
\caption{Concentration in the first phase $c_1 = G^{-1} \tilde{c} \psi_1$}
\end{subfigure}
\begin{subfigure}[b]{\textwidth}
\centering
\includegraphics[width=0.45\textwidth]{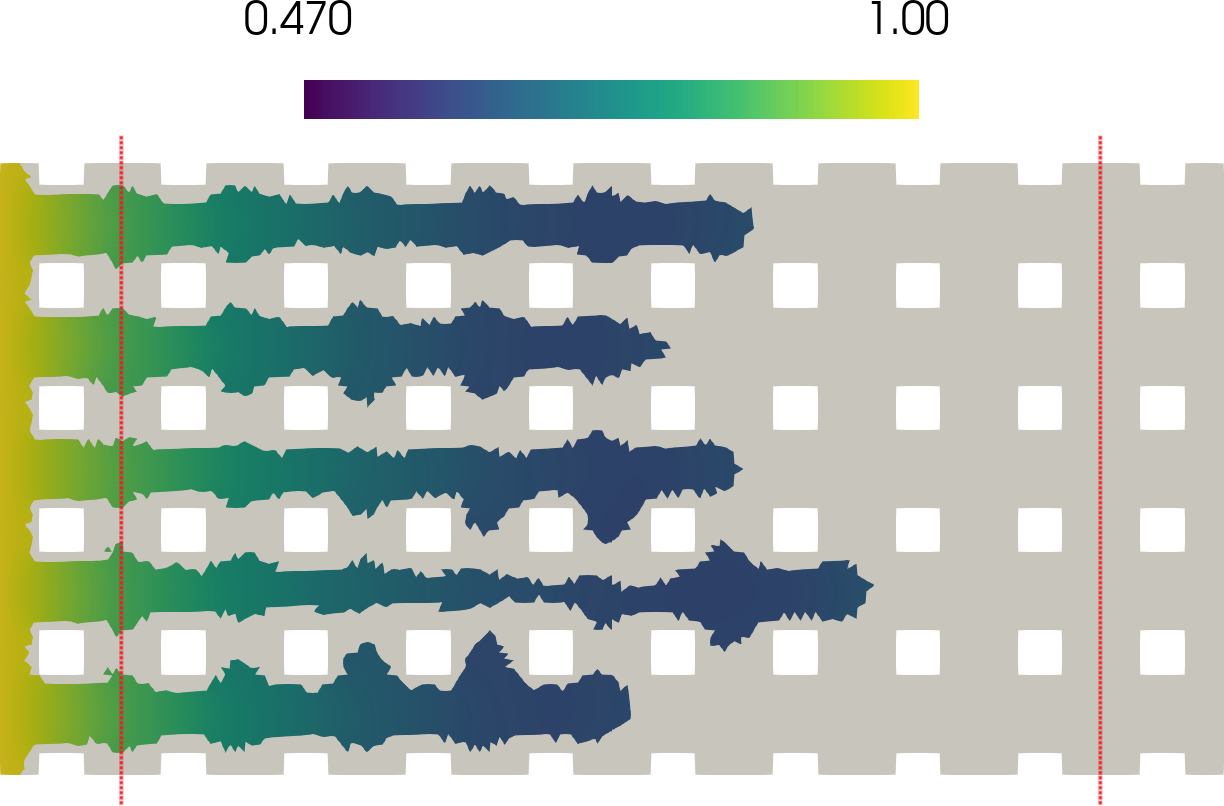}
\includegraphics[width=0.45\textwidth]{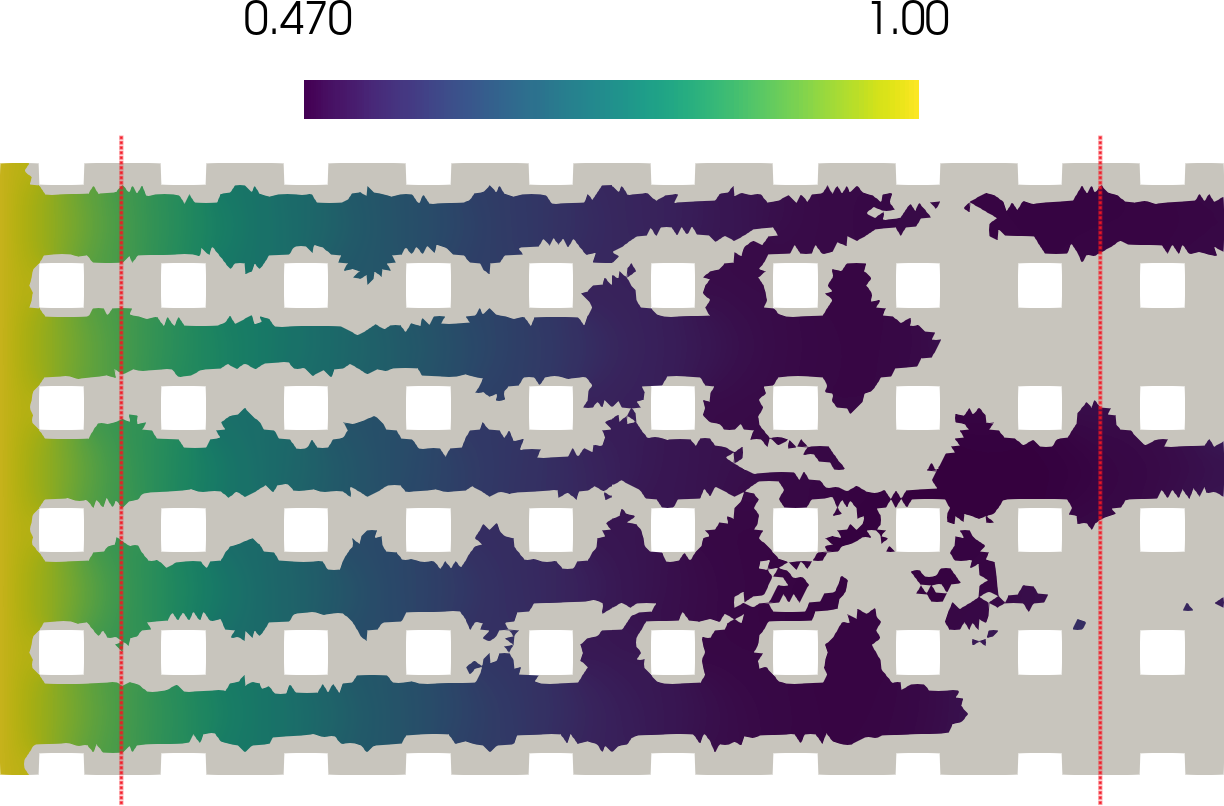}
\caption{Concentration in the second phase $c_2 = G^{-1} \tilde{c} \psi_2$}
\end{subfigure}
\caption{Fine-scale concentration distributions at the initial and final time steps of the target simulation stage for Test 1. The grey regions indicate different fluid phases. The red dotted lines divide the target (middle) and extended (left and right) regions.}
\label{fig:c_fine_results_test_1}
\end{figure}

\new{Let us first consider the fine-scale solutions.} Figure~\ref{fig:c_fine_results_test_1} presents the \new{distributions of the chemical species concentration in the two fluid phases} at the initial and final time steps of the target simulation stage. \new{One can see how the fingers of the injected fluid develop and propagate through the porous medium. As expected, the concentration in the first fluid phase is lower than that in the second fluid phase. Moreover, due to the chemical reactions, the concentrations in both phases tend to decrease over time, approaching their corresponding equilibrium values.}

\begin{figure}[hbt!]
\centering
\includegraphics[width=0.45\textwidth]{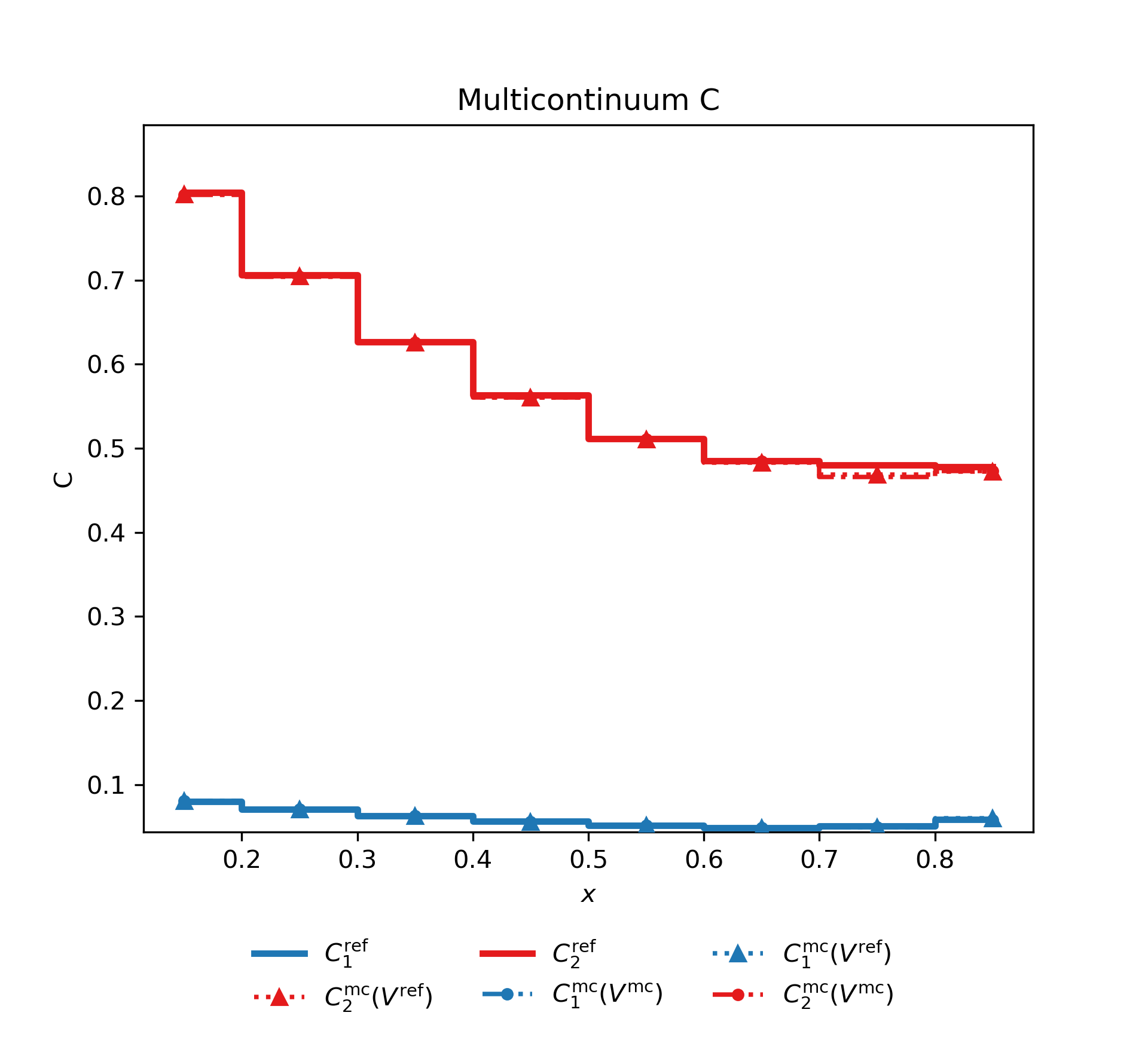}
\includegraphics[width=0.45\textwidth]{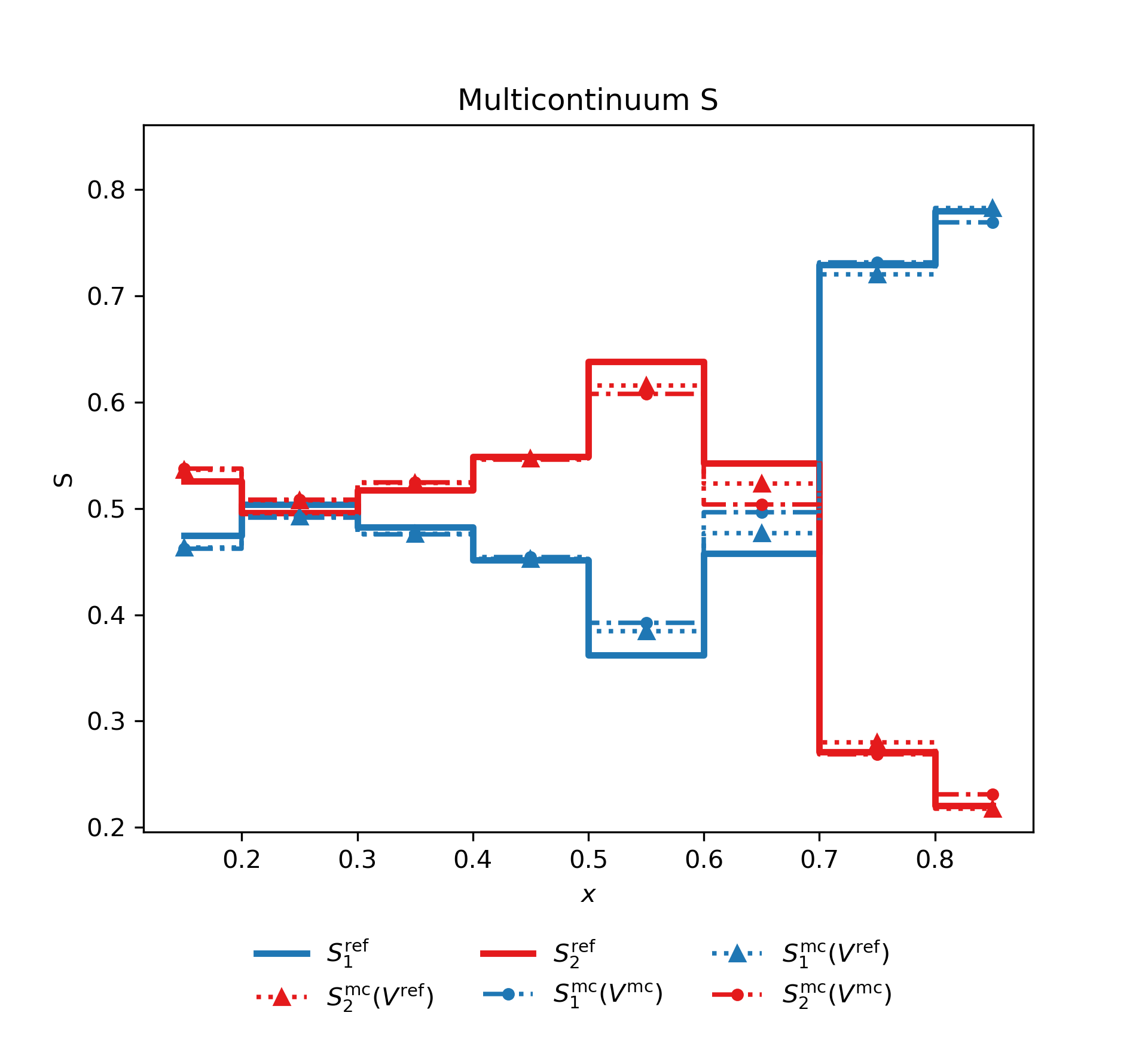}
\includegraphics[width=0.45\textwidth]{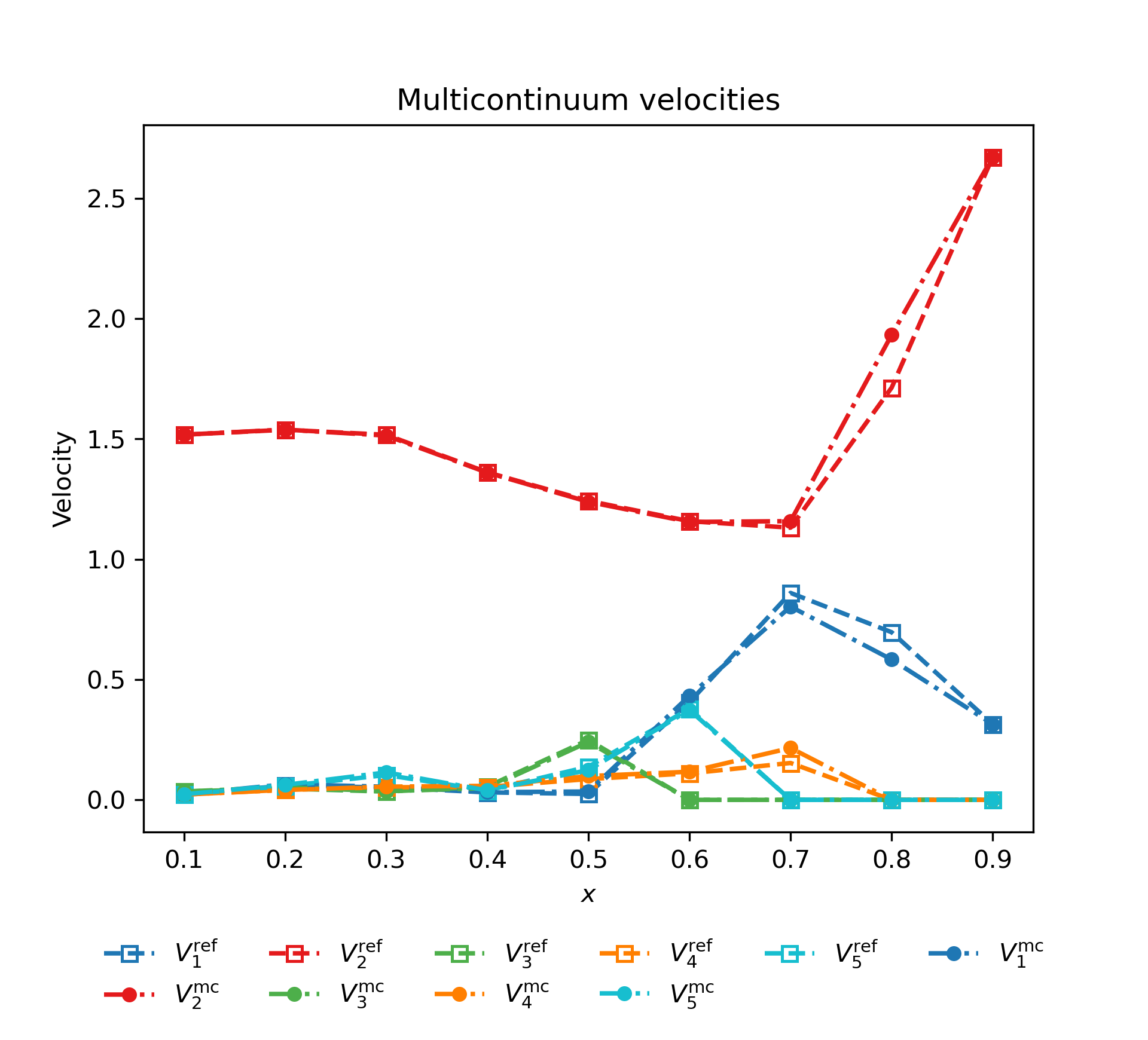}
\caption{Plots of multicontinuum concentrations, saturations, and velocities at the final time for Test 1.}
\label{fig:coarse_results_test_1}
\end{figure}

\new{Next, we consider the macroscopic solutions obtained for this test. Figure~\ref{fig:coarse_results_test_1} presents the multicontinuum concentrations, saturations, and velocities at the final time of the target simulation stage. The presented results are obtained using the global approach for the construction of the velocity basis functions. Note that, at the final time, we have five continua for velocity, three of which correspond to ganglia of the first fluid phase. To investigate the influence of the velocity approximation on the accuracy of the macroscopic concentration and saturation models, we present the results obtained using both the reference velocities $V^{\mathrm{ref}}$ and the multicontinuum velocities $V^{\mathrm{mc}}$. One can see that the multicontinuum concentrations and saturations are in good agreement with the corresponding reference solutions in both cases.}

\new{Let us now consider the relative $L^2$ errors of the multicontinuum velocities presented in Table~\ref{tabs:two_phase_test_1_V_errors}. For the first two continua corresponding to the main fluid phases, we obtain relative errors of $10.64\%$ and $4.60\%$, respectively. For the ganglia continua, the relative errors are below $5\%$, except for the fourth continuum, for which the error is $28.46\%$. Note that the reference velocity of this continuum is small in magnitude (see Figure~\ref{fig:coarse_results_test_1}). As a result, even small absolute errors can lead to relatively large relative errors. Overall, we obtain reasonable accuracy for the multicontinuum velocities.}

\begin{table}[hbt!]
\caption{Relative $L^2$ errors of multicontinuum velocities at the final time for Test 1.}
\label{tabs:two_phase_test_1_V_errors}
\centering
\begin{tabular}{llllll}
\hline
 Error $e_V^{(i)}$                                                                      & $e_V^{(1)}$   & $e_V^{(2)}$   & $e_V^{(3)}$   & $e_V^{(4)}$   & $e_V^{(5)}$   \\
\hline
 $\|V_i^{\mathrm{mc}} - V_i^{\mathrm{ref}}\|_2 / \|V_i^{\mathrm{ref}}\|_2 \times 100\%$ & 10.64 \%      & 4.60 \%       & 4.61 \%       & 28.46 \%      & 4.55 \%       \\
\hline
\end{tabular}
\end{table}

\new{Next, we consider the errors of the multicontinuum concentrations and saturations. For a more detailed analysis, we decompose the total error into two contributions. The first contribution, referred to as the model error, is the difference between the multicontinuum solution computed using the reference velocities and the corresponding reference solution. The second contribution, referred to as the velocity effect, is the difference between the multicontinuum solutions computed using the multicontinuum and reference velocities, respectively. We normalize the $L^2$ norms of both contributions and the total error by the $L^2$ norm of the corresponding reference solution.}

\new{Note that the two error contributions can partially compensate for each other. To investigate their interaction, we compute the cosine of the angle $\vartheta_i$ between the corresponding error vectors for each continuum $i$. For $\cos\vartheta_i<0$, the two error contributions partially compensate for each other, and the squared total error is smaller than the sum of the squared individual errors. For $\cos\vartheta_i>0$, the opposite holds. In the case of $\cos\vartheta_i=0$, the two error contributions are orthogonal, and the squared total error is equal to the sum of the squared individual errors. Note that, for saturations, we have $\cos\vartheta_1=\cos\vartheta_2$. Indeed, due to the relation $S_1=1-S_2$, both the model error and the velocity effect change sign when passing from one continuum to the other. Thus, the angle between the corresponding error vectors remains unchanged.}

\new{Table \ref{tabs:two_phase_test_1_C_errors} presents the relative $L^2$ errors of the multicontinuum concentrations at the final time. One can see that the model errors are small for both continua. For the first continuum, the model error and the velocity effect are comparable in magnitude. However, since $\cos\vartheta_1=-0.69$, these two contributions partially compensate for each other, resulting in a total error smaller than either of the individual errors. For the second continuum, the velocity effect is considerably smaller than the model error. In this case, we have $\cos\vartheta_2=0.49$, and the total error increases from $0.83\%$ to $0.96\%$ compared to the model error. Overall, the total errors of the multicontinuum concentrations are below $1\%$ for both continua.}

\begin{table}[hbt!]
\caption{Relative $L^2$ errors of multicontinuum C at the final time for Test 1.}
\label{tabs:two_phase_test_1_C_errors}
\centering
\begin{tabular}{lll}
\hline
 Error                                                                                                                                     & $C_{1}$   & $C_{2}$   \\
\hline
 Model error, $\|C_i^{\mathrm{mc}}(V^{\mathrm{ref}}) - C_i^{\mathrm{ref}}\|_2 / \|C_i^{\mathrm{ref}}\|_2 \times 100\%$                     & 1.14 \%   & 0.83 \%   \\
 Velocity effect, $\|C_i^{\mathrm{mc}}(V^{\mathrm{mc}}) - C_i^{\mathrm{mc}}(V^{\mathrm{ref}})\|_2 / \|C_i^{\mathrm{ref}}\|_2 \times 100\%$ & 1.11 \%   & 0.23 \%   \\
 Total error, $\|C_i^{\mathrm{mc}}(V^{\mathrm{mc}}) - C_i^{\mathrm{ref}}\|_2 / \|C_i^{\mathrm{ref}}\|_2 \times 100\%$                      & 0.88 \%   & 0.96 \%   \\
 $\cos \vartheta_i$                                                                                                                        & $-0.69$   & $0.49$    \\
\hline
\end{tabular}
\end{table}

\new{Finally, we consider the relative $L^2$ errors of the multicontinuum saturations presented in Table \ref{tabs:two_phase_test_1_S_errors}. One can see that both the model errors and the velocity effects are larger than those for the multicontinuum concentrations. For both continua, the velocity effect is slightly smaller than the model error. Moreover, we have $\cos\vartheta_1=\cos\vartheta_2=0.44$, indicating a positive contribution of the interaction between the two errors to the squared total error. The resulting relative errors are $3.48\%$ and $3.89\%$ for the first and second continua, respectively. Overall, the proposed macroscopic model provides good accuracy for both multicontinuum concentrations and saturations.}

\begin{table}[hbt!]
\caption{Relative $L^2$ errors of multicontinuum S at the final time for Test 1.}
\label{tabs:two_phase_test_1_S_errors}
\centering
\begin{tabular}{lll}
\hline
 Error                                                                                                                                     & $S_{1}$   & $S_{2}$   \\
\hline
 Model error, $\|S_i^{\mathrm{mc}}(V^{\mathrm{ref}}) - S_i^{\mathrm{ref}}\|_2 / \|S_i^{\mathrm{ref}}\|_2 \times 100\%$                     & 2.28 \%   & 2.55 \%   \\
 Velocity effect, $\|S_i^{\mathrm{mc}}(V^{\mathrm{mc}}) - S_i^{\mathrm{mc}}(V^{\mathrm{ref}})\|_2 / \|S_i^{\mathrm{ref}}\|_2 \times 100\%$ & 1.80 \%   & 2.02 \%   \\
 Total error, $\|S_i^{\mathrm{mc}}(V^{\mathrm{mc}}) - S_i^{\mathrm{ref}}\|_2 / \|S_i^{\mathrm{ref}}\|_2 \times 100\%$                      & 3.48 \%   & 3.89 \%   \\
 $\cos \vartheta_i$                                                                                                                        & $0.44$    & $0.44$    \\
\hline
\end{tabular}
\end{table}

\subsection*{\new{Test 2}}

\begin{figure}[hbt!]
\centering
\begin{subfigure}[b]{\textwidth}
\centering
\includegraphics[width=0.45\textwidth]{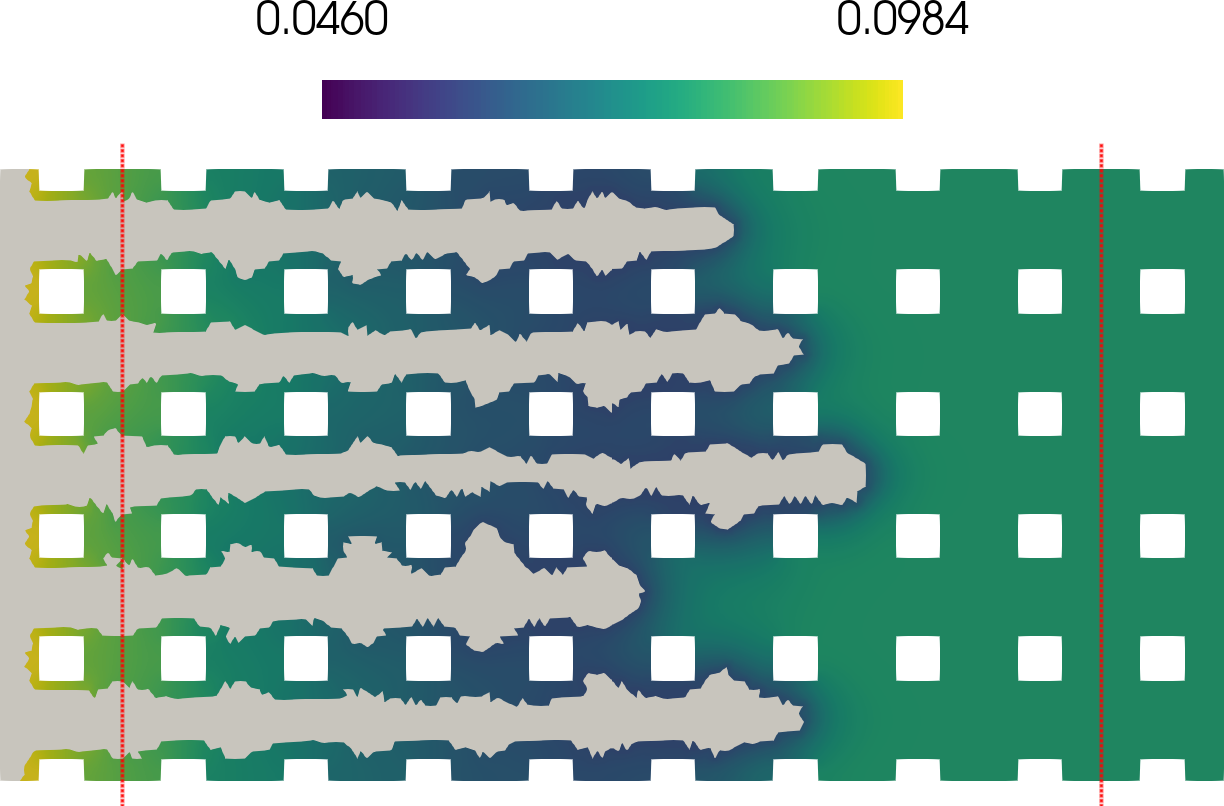}
\includegraphics[width=0.45\textwidth]{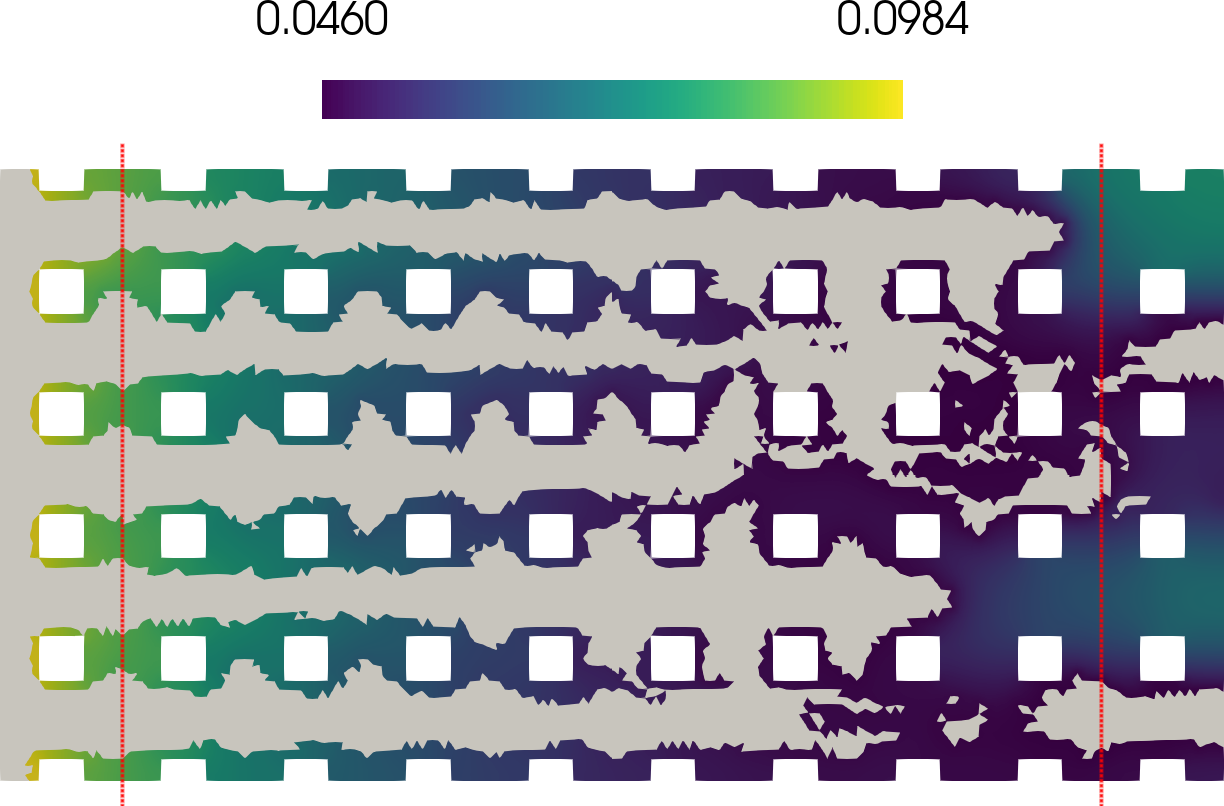}
\caption{Concentration in the first phase $c_1 = G^{-1} \tilde{c} \psi_1$}
\end{subfigure}
\begin{subfigure}[b]{\textwidth}
\centering
\includegraphics[width=0.45\textwidth]{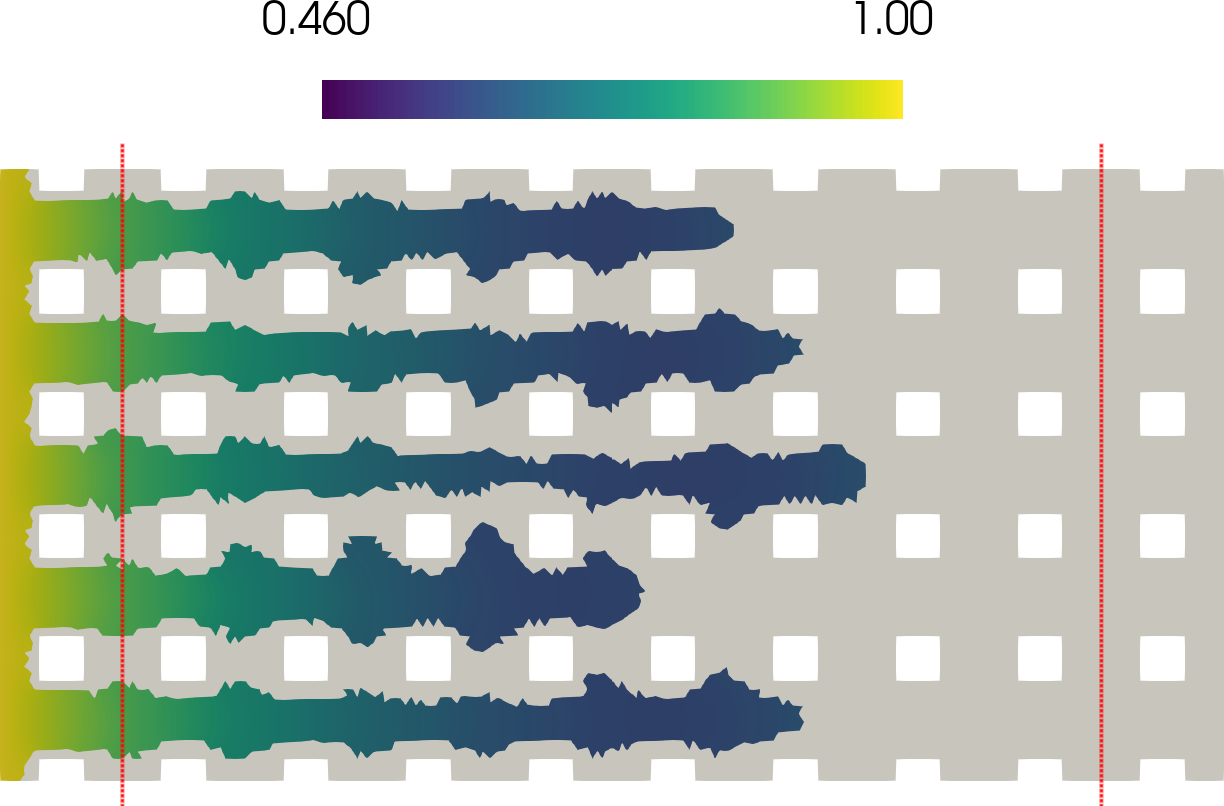}
\includegraphics[width=0.45\textwidth]{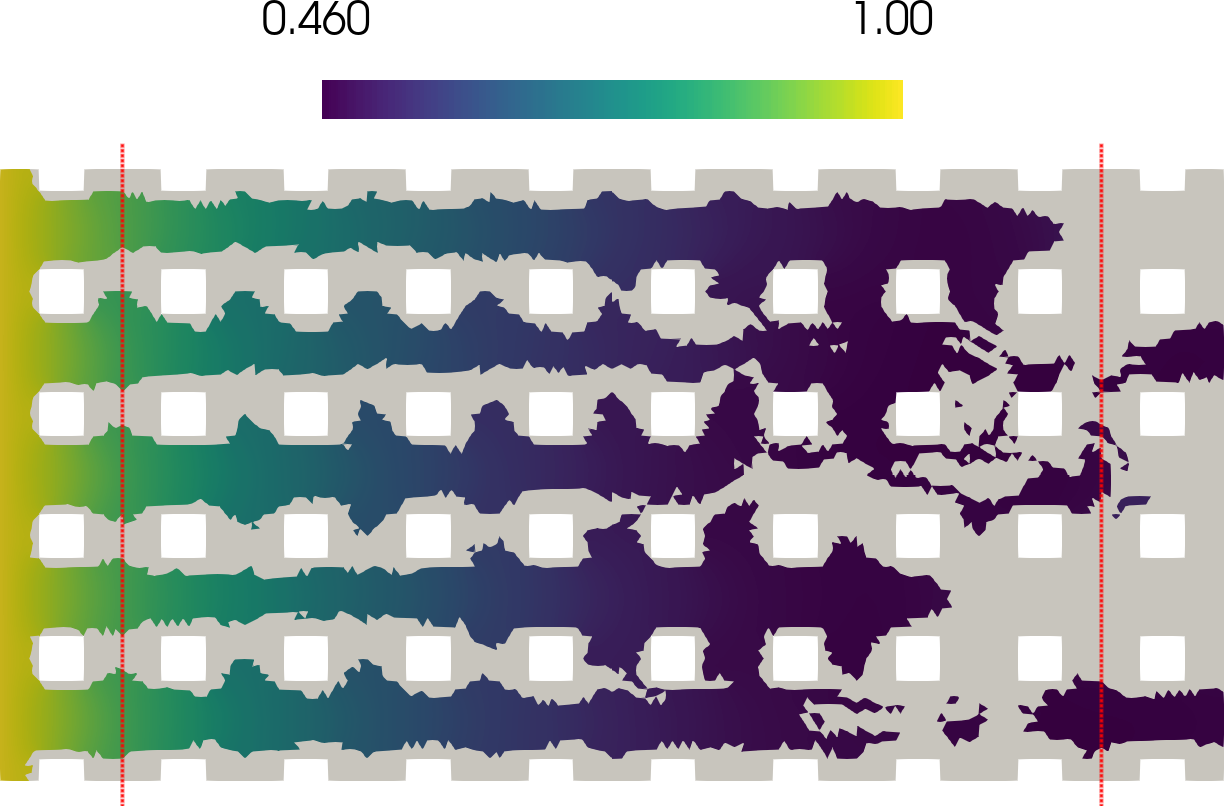}
\caption{Concentration in the second phase $c_2 = G^{-1} \tilde{c} \psi_2$}
\end{subfigure}
\caption{Fine-scale concentration distributions at the initial and final time steps of the target simulation stage for Test 2. The grey regions indicate different fluid phases. The red dotted lines divide the target (middle) and extended (left and right) regions.}
\label{fig:c_fine_results_test_2}
\end{figure}

\new{Let us now consider the second case of fingers realization. Figure \ref{fig:c_fine_results_test_2} presents the fine-scale concentration distributions in both fluid phases at the initial and final time steps of the target simulation stage. Comparing Figures~\ref{fig:c_fine_results_test_1} and~\ref{fig:c_fine_results_test_2}, one can see that the fingers develop differently in the two tests, resulting in different configurations of the trapped regions of the first fluid phase. As in Test 1, we observe a decrease in the concentrations in both fluid phases due to the chemical reactions.}

\begin{figure}[hbt!]
\centering
\includegraphics[width=0.45\textwidth]{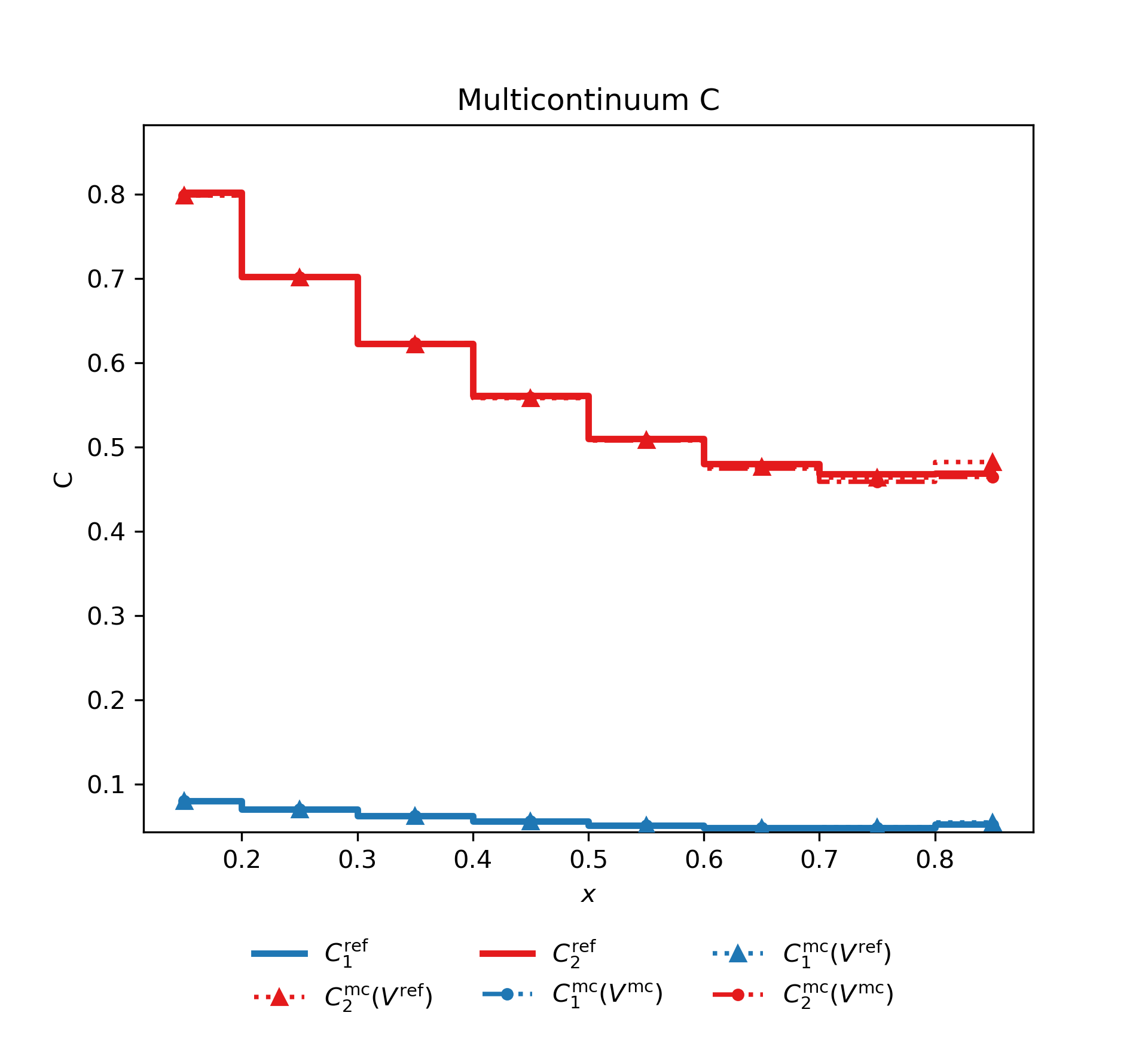}
\includegraphics[width=0.45\textwidth]{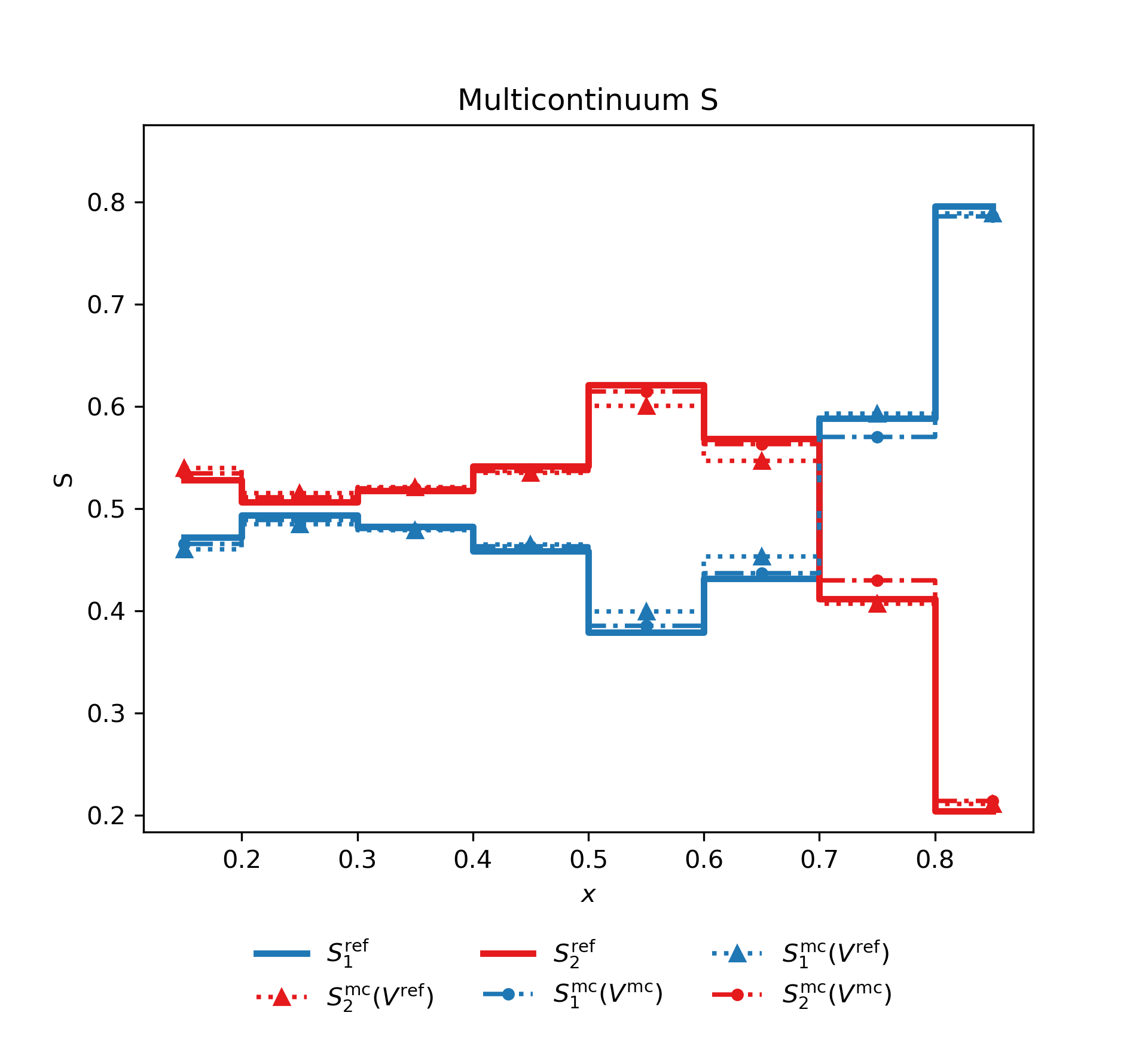}
\includegraphics[width=0.45\textwidth]{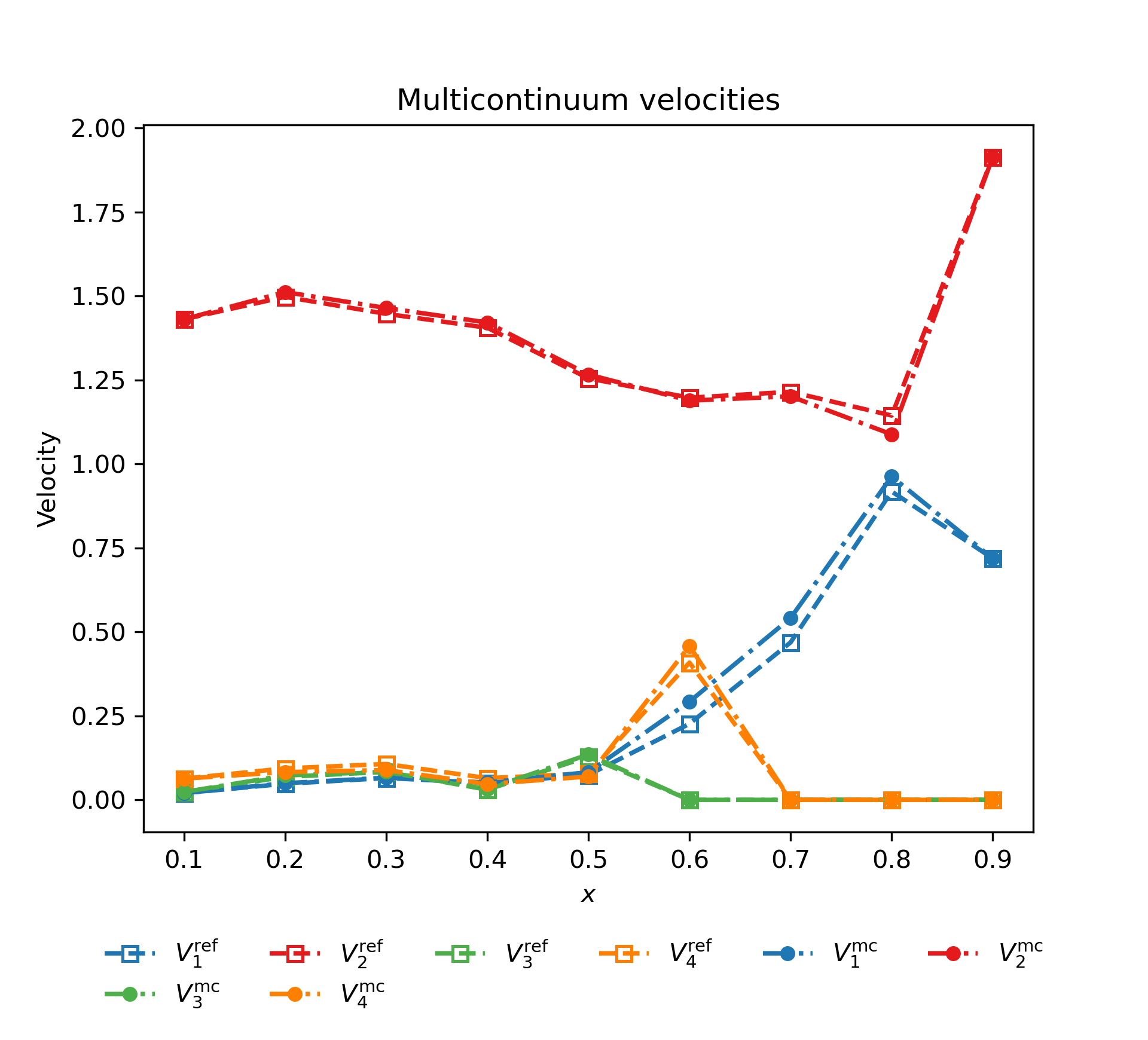}
\caption{Plots of multicontinuum concentrations, saturations, and velocities at the final time for Test 2.}
\label{fig:coarse_results_test_2}
\end{figure}

\new{Figure \ref{fig:coarse_results_test_2} presents the multicontinuum concentrations, saturations, and velocities at the final time for Test 2. In this case, we present the results obtained using the local approach for the construction of the velocity basis functions. We note that, for this finger realization, we have four continua for velocity at the final time, two of which correspond to ganglia of the first fluid phase. As in Test 1, we observe good agreement between the multicontinuum and reference velocities. Moreover, the multicontinuum concentrations and saturations computed using both the reference and multicontinuum velocities closely follow the corresponding reference solutions.}

\new{Table \ref{tabs:two_phase_test_2_V_errors} presents the relative $L^2$ errors of the multicontinuum velocities at the final time. For the first and second continua, we obtain relative errors of $8.43\%$ and $1.55\%$, respectively. For the two ganglia continua, the relative errors are $4.65\%$ and $12.81\%$, respectively. Overall, we observe that the proposed multicontinuum approach provides good accuracy for the macroscopic velocities.}

\begin{table}[hbt!]
\caption{Relative $L^2$ errors of multicontinuum velocities at the final time for Test 2.}
\label{tabs:two_phase_test_2_V_errors}
\centering
\begin{tabular}{lllll}
\hline
 Error $e_V^{(i)}$                                                                      & $e_V^{(1)}$   & $e_V^{(2)}$   & $e_V^{(3)}$   & $e_V^{(4)}$   \\
\hline
 $\|V_i^{\mathrm{mc}} - V_i^{\mathrm{ref}}\|_2 / \|V_i^{\mathrm{ref}}\|_2 \times 100\%$ & 8.43 \%       & 1.55 \%       & 4.65 \%       & 12.81 \%      \\
\hline
\end{tabular}
\end{table}

\new{Table \ref{tabs:two_phase_test_2_C_errors} presents the relative $L^2$ errors of the multicontinuum concentrations at the final time. In this test, the velocity effects are slightly larger than the corresponding model errors for both continua. However, we observe a significant cancellation of the two error contributions, with $\cos\vartheta_1=-0.99$ and $\cos\vartheta_2=-0.77$. In particular, for the first continuum, the two error vectors have nearly opposite directions, resulting in a total error of only $0.37\%$. For the second continuum, the total error is $0.72\%$.}

\begin{table}[hbt!]
\caption{Relative $L^2$ errors of multicontinuum C at the final time for Test 2.}
\label{tabs:two_phase_test_2_C_errors}
\centering
\begin{tabular}{lll}
\hline
 Error                                                                                                                                     & $C_{1}$   & $C_{2}$   \\
\hline
 Model error, $\|C_i^{\mathrm{mc}}(V^{\mathrm{ref}}) - C_i^{\mathrm{ref}}\|_2 / \|C_i^{\mathrm{ref}}\|_2 \times 100\%$                     & 1.40 \%   & 0.93 \%   \\
 Velocity effect, $\|C_i^{\mathrm{mc}}(V^{\mathrm{mc}}) - C_i^{\mathrm{mc}}(V^{\mathrm{ref}})\|_2 / \|C_i^{\mathrm{ref}}\|_2 \times 100\%$ & 1.67 \%   & 1.12 \%   \\
 Total error, $\|C_i^{\mathrm{mc}}(V^{\mathrm{mc}}) - C_i^{\mathrm{ref}}\|_2 / \|C_i^{\mathrm{ref}}\|_2 \times 100\%$                      & 0.37 \%   & 0.72 \%   \\
 $\cos \vartheta_i$                                                                                                                        & $-0.99$   & $-0.77$   \\
\hline
\end{tabular}
\end{table}

\new{Finally, we consider the relative $L^2$ errors of the multicontinuum saturations presented in Table~\ref{tabs:two_phase_test_2_S_errors}. As in Test 1, the velocity effects are slightly smaller than the corresponding model errors for both continua. However, in this case, we have $\cos\vartheta_1=\cos\vartheta_2=-0.74$, indicating a significant cancellation of the two error contributions. As a result, we obtain total errors of $1.63\%$ and $1.70\%$ for the first and second continua, respectively. Overall, the numerical results for both finger realizations show that the proposed multicontinuum model provides an accurate approximation of the macroscopic velocities, saturations, and concentrations for two-phase reactive flow in porous media.}

\begin{table}[hbt!]
\caption{Relative $L^2$ errors of multicontinuum S at the final time for Test 2.}
\label{tabs:two_phase_test_2_S_errors}
\centering
\begin{tabular}{lll}
\hline
 Error                                                                                                                                     & $S_{1}$   & $S_{2}$   \\
\hline
 Model error, $\|S_i^{\mathrm{mc}}(V^{\mathrm{ref}}) - S_i^{\mathrm{ref}}\|_2 / \|S_i^{\mathrm{ref}}\|_2 \times 100\%$                     & 2.33 \%   & 2.45 \%   \\
 Velocity effect, $\|S_i^{\mathrm{mc}}(V^{\mathrm{mc}}) - S_i^{\mathrm{mc}}(V^{\mathrm{ref}})\|_2 / \|S_i^{\mathrm{ref}}\|_2 \times 100\%$ & 2.18 \%   & 2.29 \%   \\
 Total error, $\|S_i^{\mathrm{mc}}(V^{\mathrm{mc}}) - S_i^{\mathrm{ref}}\|_2 / \|S_i^{\mathrm{ref}}\|_2 \times 100\%$                      & 1.63 \%   & 1.70 \%   \\
 $\cos \vartheta_i$                                                                                                                        & $-0.74$   & $-0.74$   \\
\hline
\end{tabular}
\end{table}

\section{Conclusions}\label{sec:conclusions}

\new{In this paper, we have developed a multicontinuum approach for the upscaling of two-phase reactive flow in porous media based on MC-GMsFEM. We have considered a pore-scale problem involving the Stokes equations coupled with the transport equations for the phase variable and the chemical species. In the proposed approach, the phase variable defines the continua, which evolve in time with the motion of the fluid phases.}

\new{One of the main difficulties in the upscaling of reactive transport is that the concentration of the chemical species can be discontinuous across the interface between the fluid phases due to the Henry condition. To account for this, we have introduced an auxiliary concentration that is continuous across the interface. We have formulated the corresponding cell problems with constraints such that the macroscopic variables represent the averages of the physical concentration in each fluid phase. Based on the multicontinuum expansions of the fine-scale fields, we have derived a coupled system of macroscopic equations for flow, saturation, and concentration.}

\new{We have presented numerical results for a model problem of two-phase reactive flow in porous media involving viscous fingering. We have considered different finger realizations and compared the multicontinuum solutions with the corresponding averages of the fine-scale reference solutions. The numerical results show that, given the time-dependent continuum configurations, the proposed macroscopic model can provide accurate approximations of the multicontinuum velocities, saturations, and concentrations.}

\section*{Acknowledgements}

The research of M. Al Kobaisi and D. Ammosov is supported by ADNOC's Grant No. 8434000476.

\bibliographystyle{unsrt}
\bibliography{lit}
\end{document}